\documentclass[11pt,a4paper,reqno]{amsart}
\usepackage[margin=26mm,top=27mm,bottom=28mm,headheight=14pt,headsep=13pt]{geometry}
\usepackage{amsmath,amssymb,amsthm}
\usepackage{iftex}
\ifPDFTeX
  \usepackage[T1]{fontenc}
  \usepackage{lmodern}
\else
  \usepackage[no-math]{fontspec}
\fi
\usepackage{enumitem}
\usepackage{needspace}
\usepackage{microtype}
\ifPDFTeX
  \makeatletter
  \AtBeginDocument{\begingroup\small\check@mathfonts\endgroup}
  \makeatother
\fi
\usepackage[unicode,hidelinks,bookmarksnumbered]{hyperref}
\hypersetup{pdftitle={Mean Dimension, Optimal Metrics, and Small-Entropy Factors},
 pdfauthor={Xianqiang Li and Ruxi Shi},pdfsubject={Topological dynamics},
 pdfkeywords={mean dimension, metric mean dimension, optimal metrics,
 finite-entropy factors, intermediate factors, dynamical Pontryagin--Schnirelmann problem}}
\setlist[enumerate,1]{label=\textup{(\roman*)},leftmargin=2.2em,itemsep=2pt,topsep=4pt}
\newtheorem{mainthm}{Theorem}

\newtheorem{lemma}{Lemma}[section]
\newtheorem{proposition}[lemma]{Proposition}
\newtheorem{corollary}[lemma]{Corollary}
\theoremstyle{definition}
\newtheorem*{definition}{Definition}
\newtheorem{numbereddefinition}[lemma]{Definition}
\newtheorem{example}[lemma]{Example}
\theoremstyle{remark}
\newtheorem*{remark}{Remark}
\numberwithin{equation}{section}
\newcommand{\R}{\mathbb R}
\newcommand{\C}{\mathbb C}
\newcommand{\Z}{\mathbb Z}

\newcommand{\Prob}{\mathbb P}
\newcommand{\E}{\mathbb E}
\newcommand{\cP}{\mathcal P}
\newcommand{\cD}{\mathcal D}
\newcommand{\eps}{\varepsilon}
\newcommand{\op}{\mathrm{op}}
\newcommand{\id}{\mathrm{id}}
\newcommand{\norm}[1]{\lVert #1\rVert}
\newcommand{\htop}{h_{\mathrm{top}}}
\newcommand{\Hfin}{h_{\mathrm{fin}}}
\newcommand{\obsmd}{\underline{\mathrm{mdim}}}
\newcommand{\lowmd}{\underline{\mathrm{mdim}}_{\mathrm M}}
\newcommand{\upmd}{\overline{\mathrm{mdim}}_{\mathrm M}}
\DeclareMathOperator{\mdim}{mdim}
\DeclareMathOperator{\dist}{dist}

\DeclareMathOperator{\tr}{tr}
\DeclareMathOperator{\rank}{rank}

\newcommand{\arxiv}[1]{\href{https://arxiv.org/abs/#1}{arXiv:\nolinkurl{#1}}}
\allowdisplaybreaks[1]
\title[Mean Dimension, Optimal Metrics, and Small-Entropy Factors]
{Mean Dimension, Optimal Metrics,\\ and Small-Entropy Factors}

\author{Xianqiang Li}
\address{Shanghai Center for Mathematical Sciences, Fudan University, 200438 Shanghai, China}
\email{26110840010@m.fudan.edu.cn}

\author{Ruxi Shi}
\address{Shanghai Center for Mathematical Sciences, Fudan University, 200438 Shanghai, China}
\email{ruxishi@fudan.edu.cn}

\date{}

\begin{document}
\begin{abstract}
For a dynamical system $(X,T)$, let
$\mathrm{mdim}_{\mathrm{M}}(X,T)$ denote the infimum of the
lower metric mean dimension over all compatible metrics on $X$.
This topological invariant was introduced by Lindenstrauss
and Weiss in 2000, but little is known about its general
properties.
We prove that a single compatible metric simultaneously
minimizes the lower and upper metric mean dimensions and that
both minima equal $\mathrm{mdim}_{\mathrm{M}}(X,T)$.
We also characterize $\mathrm{mdim}_{\mathrm{M}}(X,T)$
in terms of the covering rates of finite-dimensional observables.

We construct a subshift $(Z,\sigma)$ of $[0,1]^{\mathbb{Z}}$
with dense periodic points, zero mean dimension, and
$\mathrm{mdim}_{\mathrm{M}}(Z,\sigma)=1$.
This gives negative answers to both versions of the dynamical
Pontryagin--Schnirelmann problem considered by Lindenstrauss
and Tsukamoto.
Every nontrivial factor of this subshift has zero mean dimension
and infinite topological entropy, disproving a conjecture of
Jin and Qiao.

We prove that $\mathrm{mdim}_{\mathrm{M}}(X,T)=0$ exactly when
factors of arbitrarily small entropy separate points.
For every factor map $\pi:X\to Y$ with $\htop(X)<\infty$,
intermediate factors $X\to W\to Y$ realize every entropy in
$[\htop(Y),\htop(X)]$.
If $\htop(Y)<t\le\htop(X)$, then the map $X\to W$ can also
be chosen to be injective on any prescribed countable set.
\end{abstract}
\maketitle

\section{Introduction}\label{sec:intro}

The classical Pontryagin--Schnirelmann theorem identifies the covering
dimension of a compact metrizable space with the least upper Minkowski
dimension among its compatible metrics. The original statement
in~\cite{PS} uses an infimum, and the proof gives a minimum
\cite[Theorem~5.1 and footnote~16]{LT}. The dynamical analogue
raises two questions. Can a single compatible metric minimize both
lower and upper metric mean dimension? Must the resulting minimum
equal mean dimension?

Theorem~\ref{thm:optimal} gives a common minimizer for every system.
Theorem~\ref{thm:counterexample} shows how far its value can be from
mean dimension even for a subshift over the unit interval. The mean
dimension of our example is zero, yet every compatible metric gives
lower metric mean dimension at least one, the largest possible
minimum for this alphabet. To understand this gap at mean dimension
zero, Theorem~\ref{thm:zero} asks which pairs of points can be
distinguished by finite-entropy factors.

A system $(X,T)$ consists of a nonempty compact metrizable space and a
homeomorphism. A factor map is a continuous equivariant surjection.
A system is nontrivial if it has more than one point. We write
$\htop(X,T)$ for the topological entropy of $(X,T)$, or simply
$\htop(X)$ when the action is clear. For a factor map
$\pi:(X,T)\to(Y,S)$, we write $\htop(\pi)=\htop(Y,S)$ for the
entropy of its image system.

\subsection{Optimal metrics}
Write $\cD(X)$ for the set of compatible metrics on $X$. We denote lower
and upper metric mean dimension by $\lowmd$ and $\upmd$, respectively.
Lindenstrauss and Weiss~\cite{LW} proved that
\[
 \mathrm{mdim}(X,T)\le\lowmd(X,T,d)\le\upmd(X,T,d)\qquad(d\in\cD(X)).
\]

\begin{numbereddefinition}\label{def:minimum-metric}
For a system $(X,T)$, set
\[
 \mathrm{mdim}_{\mathrm{M}}(X,T):=\inf_{d\in\cD(X)}\lowmd(X,T,d)\in[0,\infty].
\]
\end{numbereddefinition}

This quantity is invariant under topological conjugacy. To describe
it without choosing a metric on $X$, fix $m\ge1$ and observe the
orbits of $(X,T)$ through a continuous map $f:X\to\R^m$.
Let $S_f^T(\tau)$ be the exponential covering rate at scale $\tau$
of the words $(f(T^t x))_{0\le t<n}$ in the sup norm
(Section~\ref{sec:rates}). The lower covering exponent of $f$ is
\[
 \obsmd_T(f)=\liminf_{\tau\to0}\frac{S_f^T(\tau)}{\log(1/\tau)}.
\]

For any compatible metric $d$ on $X$, the $d$-Lipschitz observables
are dense in $C(X,\R^m)$ and their lower covering exponents are at
most $\lowmd(X,T,d)$ (Section~\ref{sec:rates}). Thus a lower bound
for $\obsmd_T$ that holds throughout an open ball gives a lower
bound for $\lowmd(X,T,d)$ for every $d$. Define
$a_m(X,T)$ as the supremum of all such bounds.
\begin{equation}\label{eq:observable-value}
 a_m(X,T):=\sup_{\mathcal B\subset C(X,\R^m)}
              \inf_{f\in\mathcal B}\obsmd_T(f).
\end{equation}
Here $\mathcal B$ ranges over nonempty open balls in the uniform norm.

\Needspace{5\baselineskip}
\begin{mainthm}\label{thm:optimal}
For every system $(X,T)$ there is a compatible metric $d_*$ such that
\[
 \lowmd(X,T,d_*)=\upmd(X,T,d_*)=\mathrm{mdim}_{\mathrm{M}}(X,T)=\sup_{m\ge1}a_m(X,T).
\]
\end{mainthm}

We call such a metric \emph{optimal}. By the theorem, every
$b<\mathrm{mdim}_{\mathrm{M}}(X,T)$ is a strict lower bound for $\obsmd_T$
on some open ball in $C(X,\R^m)$ for a suitable $m$.

Let $\dim(X,T)$ denote the dynamical dimension introduced by
Meyerovitch~\cite{Mey}. For every system $(X,T)$ we have
\[
 \mathrm{mdim}(X,T)\le\mathrm{mdim}_{\mathrm{M}}(X,T)\le\dim(X,T).
\]
The first inequality follows from the bound of Lindenstrauss and
Weiss~\cite{LW} above. The second follows from~\cite[(1.3)]{GPW}.\footnote{In
fact, before learning of the result in~\cite[(1.3)]{GPW}, the second
author presented an inverse limit proof of this inequality in an
informal talk but did not write it up. For brevity, we invoke
\cite[(1.3)]{GPW} directly.}
For systems with the marker property the first inequality is an
equality by~\cite[Theorem~3.12]{LT}. The second can be strict even
for the identity on $[0,1]$. Its Bowen metrics are independent of
the orbit length, so $\mathrm{mdim}_{\mathrm{M}}([0,1],\id)=0$, whereas
$\dim([0,1],\id)=1$ by~\cite[Example~2.2]{GPW}.

\subsection{Finite-entropy factors, separation and entropy interpolation}
Finite-entropy factors separate points of $X$ precisely when $X$ is
an inverse limit of finite-entropy systems (Lemma~\ref{lem:inv}).
Such systems have zero mean dimension~\cite[Proposition~6.11]{Lin99}.
For systems with the marker property the converse holds
\cite[Corollary~5.4]{GLT}. For general systems, this inverse limit property holds exactly when
the infimum of the lower metric mean dimension over all compatible metrics is zero.

We say that $(X,T)$ has the \emph{approximation property} if
$a_1(X,T)=0$, that is, if for every $\xi>0$ the scalar observables
$u$ with $\obsmd_T(u)<\xi$ are dense in $C(X,\R)$.

Given a factor map $\pi:X\to Y$, an \emph{intermediate factor} of $\pi$
is a system $W$ equipped with factor maps
\[
 X\xrightarrow{\alpha}W\xrightarrow{\beta}Y,
 \qquad \beta\circ\alpha=\pi.
\]

\begin{numbereddefinition}\label{def:small-separation}
A system $(X,T)$ has the \emph{small-entropy separation property} if,
for every pair of distinct points $x,y\in X$ and every $\eps>0$,
there is a factor map $\alpha:X\to W$ such that
\[
 \alpha(x)\ne\alpha(y)\qquad\text{and}\qquad \htop(W)<\eps.
\]
\end{numbereddefinition}

\begin{numbereddefinition}\label{def:interpolation-separation}
A system $(X,T)$ has \emph{entropy interpolation with separation}
if, for every factor map $\pi:X\to Y$ with
$\htop(Y)<\infty$, every countable set $F\subseteq X$ and every finite
real number $t$ with
\[
 \htop(Y)<t\le\htop(X),
\]
there is an intermediate factor $X\xrightarrow{\alpha}W\xrightarrow{\beta}Y$
of $\pi$ such that
\[
 \htop(W)=t\qquad\text{and}\qquad \alpha|_F\text{ is injective}.
\]
\end{numbereddefinition}

The map $\alpha$ may depend on $F$. Throughout, countable sets include
finite sets.
Under the small boundary property, small-entropy separation follows
from work of Shub and Weiss and of Lindenstrauss, as stated
in~\cite[Theorem~6.7]{Lin99}. The following characterization requires
no finiteness assumption on $\htop(X)$.

\Needspace{13\baselineskip}
\begin{mainthm}\label{thm:zero}
For every system $(X,T)$ the following conditions are equivalent.
\begin{enumerate}
\item $\mathrm{mdim}_{\mathrm{M}}(X,T)=0$.
\item There is a $d\in\cD(X)$ with $\upmd(X,T,d)=0$.
\item $(X,T)$ has the approximation property.
\item $(X,T)$ is an inverse limit of systems of finite topological entropy.
\item $(X,T)$ has the small-entropy separation property.
\item $(X,T)$ has entropy interpolation with separation.
\item The functions in $C(X,\R)$ that factor through finite-entropy
factors are dense in the uniform norm.
\end{enumerate}
\end{mainthm}

The main step is (iii)$\Rightarrow$(v). A bound at a sparse sequence
of scales for a scalar observable leads, after perturbation and
continuous coding, to a factor of arbitrarily small entropy separating
a prescribed pair. The proof of Theorem~\ref{thm:zero} is independent
of Theorem~\ref{thm:optimal}.

Shub and Weiss~\cite{SW} asked when passage to a nontrivial factor
can lower entropy. Lindenstrauss~\cite{Lin95} proved interpolation
for finite-dimensional systems. McGoff and Pavlov~\cite[Theorem~1.3]{MP}
proved a relative interval theorem for zero-dimensional systems of
countable amenable groups with zero-dimensional intermediate factors.
For $\Z$-actions the following consequence imposes no dimension
restriction.

\Needspace{7\baselineskip}
\begin{corollary}\label{cor:intermediate}
Let $\pi:(X,T)\to(Y,S)$ be a factor map with $\htop(X)<\infty$.
\begin{enumerate}
\item For every $t\in[\htop(Y),\htop(X)]$ there is an intermediate
factor $X\xrightarrow{\alpha}W\xrightarrow{\beta}Y$ of $\pi$
with $\htop(W)=t$.
\item If $\htop(Y)<t\le\htop(X)$, then for every countable $F\subseteq X$
the map $\alpha$ can also be chosen injective on $F$.
\end{enumerate}
\end{corollary}

Taking $Y$ to be a point answers the question in~\cite{MP} about
lowering finite positive entropy for $\Z$-actions.
For arbitrary sources and finite-entropy targets,
Corollary~\ref{cor:finite-spectrum} determines the finite entropies
of intermediate factors. At levels strictly above $\htop(Y)$ it
also characterizes the countable sets on which $\alpha$ can be injective.

\subsection{The dynamical Pontryagin--Schnirelmann problem}
For $\Z$-actions, Lindenstrauss and Tsukamoto~\cite[Problem~1.6]{LT} asked whether
every system admits a compatible metric $d$ with
$\upmd(X,T,d)=\mathrm{mdim}(X,T)$. They also asked the corresponding question
for lower metric mean dimension. Li and Liang~\cite[Question~7.1]{LL}
posed the minimization problem for countable amenable group actions,
and Li~\cite[Question~6.6]{LiSofic} asked an analogous question for
sofic mean dimension. For $\Z$-actions Theorem~\ref{thm:optimal}
reduces both versions to the same equality
\[
 \mathrm{mdim}(X,T)=\mathrm{mdim}_{\mathrm{M}}(X,T).
\]

At mean dimension zero, Theorem~\ref{thm:zero} turns this into
Li and Liang's inverse limit question~\cite[Question~9.1]{LL}.
Must finite-entropy factors separate every pair? A single pair
that they cannot separate would suffice to disprove the equality.
We construct a system in which every finite-entropy factor map is
constant. This also addresses a conjecture of Jin and Qiao
\cite[Conjecture~3.3]{JQ}. They asked whether infinite entropy
of every nontrivial factor forces positive mean dimension of every
nontrivial factor.

\Needspace{11\baselineskip}
\begin{mainthm}\label{thm:counterexample}
There is a subshift $(Z,\sigma)$ of $[0,1]^\Z$ with dense periodic
points, containing the constant sequences $0^\Z$ and $1^\Z$, such that
\[
 0=\mdim(Z,\sigma)<\mathrm{mdim}_{\mathrm{M}}(Z,\sigma)=1.
\]
Every nontrivial factor $(Y,S)$ of $(Z,\sigma)$ satisfies
\[
 0=\mdim(Y,S)<\mathrm{mdim}_{\mathrm{M}}(Y,S),\qquad \htop(Y,S)=\infty.
\]
In particular, every finite-entropy factor map identifies $0^\Z$ and $1^\Z$.
Moreover, $Z$ has a nontrivial factor that is not homeomorphic to $Z$.
\end{mainthm}

Thus both versions of the dynamical Pontryagin--Schnirelmann problem
and the inverse limit question have negative answers already for
$\Z$-actions. The points $0^\Z$ and
$1^\Z$ also disprove the converse of~\cite[Theorem~6.13]{Lin99}.
They remain distinct in the universal zero mean dimension factor,
which here is $Z$ itself.

Jin and Qiao proved their equivalence for subshifts of block type
associated with a closed path-connected block set~\cite[Theorem~3.1]{JQ}.
Theorem~\ref{thm:counterexample} disproves it in general, and
Corollary~\ref{cor:marker} gives a counterexample with the marker
property.  Replacing the mean dimension of each factor $(Y,S)$ by
$\mathrm{mdim}_{\mathrm{M}}(Y,S)$ gives an equivalence for all systems.
\begin{corollary}\label{cor:infinite-entropy-factors}
For every system $(X,T)$, every nontrivial factor has infinite entropy
if and only if every nontrivial factor $(Y,S)$ satisfies
\[
 \mathrm{mdim}_{\mathrm{M}}(Y,S)>0.
\]
\end{corollary}
\begin{proof}
If a nontrivial factor $Y$ has $\mathrm{mdim}_{\mathrm{M}}(Y,S)=0$, then
Theorem~\ref{thm:zero}(iv) gives a nontrivial finite-entropy factor
of $Y$, hence of $X$. Conversely, every finite-entropy factor $(Y,S)$ satisfies
$\mathrm{mdim}_{\mathrm{M}}(Y,S)=0$ by the metric formula for entropy.
\end{proof}

In Theorem~\ref{thm:counterexample} the infimum of $\mathrm{mdim}_{\mathrm{M}}(Y,S)$ over
factors $(Y,S)$ separating $0^\Z$ from $1^\Z$ is nevertheless zero, by
Corollary~\ref{cor:small-mdim}. No such factor attains it.

\subsection*{Organization of the proofs}
\emph{The counterexample.}
Sections~\ref{sec:prelim}--\ref{sec:rates} and
\ref{sec:dimension}--\ref{sec:periodic} suffice for
Proposition~\ref{prop:main-construction}. Low-frequency constraints
give zero mean dimension, while Dold's theorem forces a positive
covering exponent throughout a ball of observables. This already rules out equality with mean dimension and the inverse limit
description.  Section~\ref{sec:attachment} passes to a scalar alphabet and
proves that the lower metric mean dimension is at least one independently of
Theorem~\ref{thm:optimal}.
 It uses Corollary~\ref{cor:infinite-entropy-factors} for positivity
of $\mathrm{mdim}_{\mathrm{M}}(Y,S)$ for every nontrivial factor $(Y,S)$.

\emph{Separation and interpolation.}
Sections~\ref{sec:perturb}--\ref{sec:sep} prove
Theorem~\ref{thm:zero}(iii)$\Rightarrow$(v) by filtering a Gaussian
perturbation and counting the resulting names. Section~\ref{sec:intermediate}
separates countably many pairs at summable entropy costs and then
builds the prescribed intermediate factor.

\emph{Optimal metrics.}
Section~\ref{sec:optimal} uses Section~\ref{sec:rates}, the interval
partitions of Section~\ref{subsec:names} and
Lemmas~\ref{lem:two-length-concatenation}--\ref{lem:compression}.
It counts refinements jointly over all coordinates. The scales used
to find perturbations may be sparse, while the scales of the final
metric are fixed in advance.

\subsection*{Use of generative AI}
The authors first used the AI tool to obtain an initial version
of the example in Theorem~\ref{thm:counterexample}
(a counterexample to the conjecture that every system of zero
mean dimension is an inverse limit of systems with finite
topological entropy) and to establish the equivalence of
conditions (ii) and (iv) in Theorem~\ref{thm:zero}.
While refining the example, they realized that the methods used in
its construction might also help determine when factors of arbitrarily
small entropy separate points.
With further assistance from the AI tool, the authors investigated
the topological invariant $\mathrm{mdim}_{\mathrm{M}}(X,T)$
and found that its vanishing characterizes the small-entropy
separation property.
The authors take full responsibility for the contents of the manuscript.

\section{Preliminaries}\label{sec:prelim}

Write $[n]=\{0,\ldots,n-1\}$ and $(\sigma x)_j=x_{j+1}$ for
the left shift. All logarithms are natural.

\subsection{Open covers and topological entropy}\label{subsec:entropy}
Let $(X,T)$ be a dynamical system. For a finite open cover $\alpha$
of $X$, let $N(\alpha)$ be the least cardinality of a subcover.
The join $\alpha\vee\beta$ consists of the nonempty intersections
$U\cap V$ with $U\in\alpha$ and $V\in\beta$. Write
\[
 \alpha^{[n]}=\bigvee_{t\in[n]}T^{-t}\alpha,\qquad
 \htop(T,\alpha)=\lim_{n\to\infty}\frac{\log N(\alpha^{[n]})}{n}.
\]
For a compact metric space $(K,d)$, the mesh of a finite cover is
the largest diameter of its members. Denote by $N(K,d,\eps)$ the
least cardinality of a finite open cover of $K$ of mesh less than $\eps$.
A finite cover of mesh strictly less than $\eps$ can always be
thickened to an open one of the same cardinality and mesh still
less than $\eps$, by choosing a radius less than half the slack.
For $d\in\cD(X)$, define the Bowen metric and the covering rate by
\[
 d_n(x,x')=\max_{t\in[n]}d(T^t x,T^t x'),\qquad
 S_d(\eps)=\lim_{n\to\infty}\frac{\log N(X,d_n,\eps)}{n}.
\]
Both limits exist by subadditivity, using the join of the first
cover with a translate of the second. We use the entropy formulas
\[
 \htop(X,T)=\sup_\alpha\htop(T,\alpha)=\lim_{\eps\to0}S_d(\eps),
\]
where the supremum is over all finite open covers of $X$.
We use monotonicity of topological entropy under passage to factors
and closed invariant subsystems, the product formula, and the identity
$\htop(X,T^m)=m\htop(X,T)$ for integers $m\ge1$.

\subsection{Mean dimension and metric mean dimension}\label{subsec:mdim}
For a finite open cover $\alpha$ of $X$, put
\[
 \operatorname{ord}(\alpha)=\max_{x\in X}\#\{U\in\alpha:x\in U\}-1,
 \qquad D(\alpha)=\min_{\beta\succ\alpha}\operatorname{ord}(\beta),
\]
where $\beta\succ\alpha$ means that $\beta$ is a finite open refinement
of $\alpha$. We recall two properties of $D$ from~\cite{LW}.

\begin{lemma}\label{lem:cover-dimension}
Let $\alpha$ and $\beta$ be finite open covers of $X$.
\begin{enumerate}
\item If $F:X\to P$ is a continuous map to a finite polyhedron and
each fiber of $F$ is contained in a member of $\alpha$, then
$D(\alpha)\le\dim P$.
\item $D(\alpha\vee\beta)\le D(\alpha)+D(\beta)$.
\end{enumerate}
\end{lemma}

By Lemma~\ref{lem:cover-dimension}(ii), $D(\alpha^{[n]})$ is
subadditive in $n$. Thus~\cite{LW}
\[
 \mathrm{mdim}(X,T)=\sup_\alpha\lim_{n\to\infty}\frac{D(\alpha^{[n]})}{n}
           =\sup_\alpha\inf_{n\ge1}\frac{D(\alpha^{[n]})}{n}.
\]
For $d\in\cD(X)$, the lower and upper metric mean dimensions
are defined as follows~\cite{LW,LT}.
\begin{align*}
 \lowmd(X,T,d)&=\liminf_{\eps\to0}\frac{S_d(\eps)}{\log(1/\eps)},&
 \upmd(X,T,d)&=\limsup_{\eps\to0}\frac{S_d(\eps)}{\log(1/\eps)}.
\end{align*}

\subsection{Joins of factor maps and inverse limits}\label{subsec:joins}
The \emph{join} $\bigvee_{i\in I}\pi_i$ of a finite or countable
family of factor maps $\pi_i:X\to Y_i$ is the map
$x\mapsto(\pi_i(x))_{i\in I}$ onto its image with the product action.
We use the following formulas from~\cite[Section~2.4]{MP}
and~\cite[Chapter~6]{Dow}.

\begin{lemma}\label{lem:joins}
Let $(X,T)$ be a dynamical system.
\begin{enumerate}
\item For any two factor maps $\pi_1,\pi_2$ of $(X,T)$,
\begin{equation}\label{eq:binary-join}
 \max\{\htop(\pi_1),\htop(\pi_2)\}\le \htop(\pi_1\vee\pi_2)
 \le \htop(\pi_1)+\htop(\pi_2).
\end{equation}

\item For any sequence $(\pi_i)_{i\ge1}$ of factor maps of $(X,T)$,
\begin{equation}\label{eq:join}
 \htop\Big(\bigvee_{i\ge1}\pi_i\Big)
 =\sup_{j\ge1}\htop\Big(\bigvee_{i=1}^{j}\pi_i\Big).
\end{equation}
\end{enumerate}
\end{lemma}

Any family of factor maps has a countable subfamily separating
exactly the same pairs. Indeed, the open sets
$\{(x,y):\psi(x)\ne\psi(y)\}$ have a countable subcover of their
union by second countability of $X^2$. If the family separates all
points, the resulting join is a conjugacy by compactness.

Put
\[
 \Hfin(X)=\sup\{\htop(\psi):\psi\text{ is a finite-entropy factor map of }X\}.
\]

\begin{lemma}\label{lem:inv}
Let $(X,T)$ be a dynamical system. Then there is a factor map $q:X\to Q$ such that
\[
 q(x)=q(y)\quad\Longleftrightarrow\quad
 \psi(x)=\psi(y)\ \text{for every finite-entropy factor map }\psi.
\]
Every such $\psi$ factors through $q$. The system $Q$ is an inverse
limit of finite-entropy systems and $\htop(Q)=\Hfin(X)$.
Moreover, $q$ is a conjugacy if and only if $X$ is itself such an
inverse limit. In that case some $d\in\cD(X)$ satisfies $\upmd(X,T,d)=0$.
\end{lemma}

\begin{proof}
Take $q$ to be the join of such a countable subfamily of the
finite-entropy factor maps, padding with point factors if necessary.
Every finite-entropy factor map is constant on its fibers and hence
descends to $Q$ by the quotient property.

The first $j$ coordinates give a finite join $Y_j$ of finite entropy
by \eqref{eq:binary-join}. With the natural projections as bonding
maps, $Q=\varprojlim Y_j$ up to conjugacy, since every compatible
tuple determines nested nonempty closed fibers in $X$. By \eqref{eq:join},
$\htop(Q)=\sup_j\htop(Y_j)\le\Hfin(X)$. The reverse inequality follows
from the factorization above. If $X$ is an inverse limit of finite-entropy
systems, its coordinate factors separate points, so $q$ is a conjugacy.
The converse follows from the description of $Q$.

For the metric assertion of~\cite[Appendix~A, Proposition~A.1]{BS},
identify $X$ with the inverse limit. Take compatible metrics $d_j$
of diameter at most one on $Y_j$, write $\pi_j:X\to Y_j$ for the
projections and set
\[
 h_j=\htop(Y_j),\qquad w_j=e^{-j(1+h_j)},\qquad
 d=\sup_{j\ge1} w_j\pi_j^*d_j .
\]
The coordinates separate points and the tails vanish uniformly, so
$d$ is compatible. For $w_{j+1}<\tau\le w_j$ the first $j$ terms
descend to $Y_j$ and their maximum defines a compatible metric there.
Pulling back a Bowen cover for this metric at scale $\tau$ suffices,
since the remaining terms are bounded by $w_{j+1}$. Hence
$S_d(\tau)\le h_j$ and $S_d(\tau)/\log(1/\tau)\le1/j$.
\end{proof}

\begin{lemma}\label{lem:lift}
If $\alpha:(X,T^p)\to(Y,S)$ is a factor map with $p\ge1$, then
$\widetilde\alpha(x)=(\alpha(T^ix))_{i\in[p]}$ defines a factor of
$(X,T)$ of entropy at most $\htop(Y,S)$ separating every pair
separated by $\alpha$.
\end{lemma}

\begin{proof}
The action on the image is
$V(y_0,\ldots,y_{p-1})=(y_1,\ldots,y_{p-1},Sy_0)$.
Since $V^p$ is the restriction of $S^{\times p}$,
$p\htop(\widetilde\alpha)\le p\htop(Y,S)$. The first coordinate
is $\alpha$.
\end{proof}

\subsection{Finite words and the discrete Fourier transform}\label{subsec:words}
A \emph{word} of length $N$ over a set $A$ is a finite sequence
$w=(w_t)_{t\in[N]}\in A^N$. For a word
$w=(w_t)_{t\in[N]}\in(\R^m)^N$ we use the unnormalized Euclidean norm $\norm w_2^2=\sum_{t\in[N]}\norm{w_t}_2^2$ and the
unitary discrete Fourier transform
\[
 \widehat w(k)=\frac{1}{\sqrt N}\sum_{t\in[N]} w_t e^{-2\pi i kt/N},
 \qquad k\in[N].
\]
Writing $\sigma_N$ for the left cyclic shift, we have
\[
 \widehat{\sigma_N w}(k)=e^{2\pi i k/N}\widehat w(k),\qquad
 \widehat w(-k)=\overline{\widehat w(k)},\qquad
 \sum_{k\in[N]}\norm{\widehat w(k)}_2^2=\norm w_2^2,
\]
where the frequency indices are taken modulo $N$. The last identity
is Parseval's formula.

To count subsets of positions in a word, we use the binary entropy
function $H(b)=-b\log b-(1-b)\log(1-b)$ for $0<b<1$. For every
integer $N\ge1$,
\begin{equation}\label{eq:binom}
 \sum_{j\le bN}\binom Nj\le \exp(NH(b))\qquad(0<b\le1/2).
\end{equation}
Indeed, for $0\le j\le bN$ we have
$b^j(1-b)^{N-j}\ge\exp(-NH(b))$. The bound follows from the binomial
expansion of $(b+(1-b))^N$.

We use one Fourier covering estimate in Sections~\ref{sec:perturb}
and~\ref{sec:optimal}. Suppose $\norm w_2\le M\sqrt N$ and
$\norm{\widehat w|_{J^c}}_2\le\eta\sqrt N$ for some $J$ in a family
$\mathcal J$ of subsets of $[N]$ of size at most $r$. All such real
words admit a common set $\mathcal V$ of real templates satisfying
\begin{equation}\label{eq:templates}
 |\mathcal V|\le|\mathcal J|(1+2M/\eta)^{2mr},\qquad
 \min_{v\in\mathcal V}\norm{w-v}_2\le2\eta\sqrt N.
\end{equation}
Indeed, for each $J$ take an $\eta\sqrt N$-net of the radius-$M\sqrt N$
ball on $J$, extend by zero, invert the transform and take real
parts. Volume comparison gives the count and Parseval gives the error.
If each $J$ is symmetric under negation, conjugate symmetry reduces
the real dimension to $m|J|$ and the exponent to $mr$.

\subsection{Equivariant maps between representations}\label{subsec:dold}
For a prime $p$, write $\mathbb Z_p=\Z/p\Z$. If $V$ is a finite-dimensional
real representation of $\mathbb Z_p$, let $S(V)$ denote its unit sphere for
a $\mathbb Z_p$-invariant norm. The action on $S(V)$ is free if no nonidentity
element fixes a point of $S(V)$. We use the following form of Dold's
theorem~\cite{Dold} (see also~\cite[Theorem~5.14]{HSZ}).

\begin{lemma}\label{lem:dold}
Let $V$ and $E$ be finite-dimensional real representations of $\mathbb Z_p$
with free actions on $S(V)$ and $S(E)$. If $\dim_\R E<\dim_\R V$,
then every continuous $\mathbb Z_p$-equivariant map $F:S(V)\to E$ has a zero.
\end{lemma}

For $E=\{0\}$ the conclusion is immediate. Otherwise a map without
a zero would normalize to an equivariant map
$S(V)\to S(E)$, contrary to Dold's theorem since $S(V)$ is
$(\dim_\R V-2)$-connected and $\dim S(E)\le\dim_\R V-2$.

\section{Covering rates of observables}\label{sec:rates}

\subsection{Comparison with metric covering rates and entropy}
For $f\in C(X,\R^m)$ write
\[
 I_f^{[n]}(x)=(f(T^t x))_{t\in[n]},\qquad
 N_f^T(n,\tau)=N(I_f^{[n]}(X),\norm\cdot_\infty,\tau),
\]
where the norm is the maximum over all times and coordinates. Put
\[
 S_f^T(\tau)=\lim_{n\to\infty}\frac{\log N_f^T(n,\tau)}n,\qquad
 \obsmd_T(f)=\liminf_{\tau\to0}\frac{S_f^T(\tau)}{\log(1/\tau)}.
\]
We omit the superscript $T$ when the action is clear.
The following comparisons relate this exponent to the shift
observed through $f$ (see~\cite[Section~4]{LW} and~\cite[Chapter~6]{Dow}).

\begin{lemma}\label{lem:rates}
Let $(X,T)$ be a dynamical system and let $f\in C(X,\R^m)$.
\begin{enumerate}
\item For every $\tau>0$ and all $k,n\ge1$,
\[
 N_f(k+n,\tau)\le N_f(k,\tau)N_f(n,\tau).
\]
In particular, the limit defining $S_f(\tau)$ exists.

\item If $f$ is $L$-Lipschitz with respect to $d\in\cD(X)$, $L\ge1$, then
\begin{equation}\label{eq:Lip}
 S_f(L\eps)\le S_d(\eps)\qquad(\eps>0).
\end{equation}

\item If $f=\phi\circ\pi$ for a factor map $\pi:(X,T)\to(Y,S)$
and $\phi\in C(Y,\R^m)$, then
\begin{equation}\label{eq:factor}
 S_f(\tau)\le \htop(Y)\qquad(\tau>0).
\end{equation}

\item On the shift factor $Y_f=\{(f(T^jx))_{j\in\Z}:x\in X\}$ use
the metric $d(v,w)=\tfrac13\sum_{j\in\Z}2^{-|j|}\norm{v_j-w_j}_\infty$.
Then
\begin{equation}\label{eq:word-entropy}
 S_f(6\tau)\le S_d(2\tau)\le S_f(\tau)\qquad(\tau>0).
\end{equation}
In particular, $\htop(Y_f,\sigma)=\lim_{\tau\to0}S_f(\tau)$ and
$\lowmd(Y_f,\sigma,d)=\obsmd_T(f)$.
\end{enumerate}
\end{lemma}

\begin{proof}
Joining the covers of two consecutive subwords proves (i).
For (ii), the word map sends a Bowen cover of mesh less than $\eps$
to a cover of mesh less than $L\eps$, which we may thicken as in
Section~\ref{subsec:entropy}. For (iii), choose a compatible metric
$e$ on $Y$ and $\delta>0$ so that $e(y,y')<\delta$ implies
$\norm{\phi(y)-\phi(y')}_\infty<\tau/2$. The same argument gives
$S_f(\tau)\le S_e(\delta)\le\htop(Y)$.

For (iv), the projection at zero is $3$-Lipschitz, giving
$S_f(3\tau)\le S_d(\tau)$. Choose $\ell$ so that the tail $|j|>\ell$
in $d$ is uniformly less than $\tau$. Pulling back a word cover on
$[-\ell,n+\ell)$ gives $N(Y_f,d_n,2\tau)\le N_f(n+2\ell,\tau)$.
Let $n\to\infty$ with $\ell$ fixed and then $\tau\to0$.
\end{proof}

\subsection{The approximation property}\label{subsec:approx}
The approximation property is the condition $a_1(X,T)=0$ in
the notation of \eqref{eq:observable-value}. Good scales for different
scalar observables need not coincide, so we treat vector observables directly.

\begin{lemma}\label{lem:approx}
Let $\mathcal B\subset C(X,\R^m)$ be a nonempty open ball.
\begin{enumerate}
\item For $b>\mathrm{mdim}_{\mathrm{M}}(X,T)$ there is $u\in\mathcal B$ with
$\obsmd_T(u)<b$. In particular, $a_m(X,T)\le\mathrm{mdim}_{\mathrm{M}}(X,T)$.
\item If $\obsmd_T(u)<b$, then for every $r_0>0$ there is
$0<r<\min\{1,r_0\}$ such that for every sufficiently large $n$,
\begin{equation}\label{eq:equal-radius}
 I_u^{[n]}(X)\subseteq\bigcup_{i=1}^N B_\infty(y^i,r),\qquad
 y^i\in I_u^{[n]}(X),\qquad Nr^{bn}\le1.
\end{equation}
\end{enumerate}
\end{lemma}

\begin{proof}
Choose $d\in\cD(X)$ with $\lowmd(X,T,d)<b$. For the center
$f=(f_1,\ldots,f_m)$ of $\mathcal B$ put
\[
 u_{L,j}(x)=\inf_{y\in X}\big(f_j(y)+Ld(x,y)\big).
\]
These functions are $L$-Lipschitz and converge uniformly to $f_j$
by uniform continuity. For a common sufficiently large $L\ge1$ the
vector $u=(u_{L,j})_{j=1}^m$ lies in $\mathcal B$. By \eqref{eq:Lip},
$\obsmd_T(u)\le\lowmd(X,T,d)<b$, proving (i).
For (ii), choose $r$ in the given range with $S_u(r)<b\log(1/r)$.
Then $N_u(n,r)\le r^{-bn}$ for every sufficiently large $n$.
Choose one word in each member of a minimal cover of mesh less
than $r$. The balls about these words give \eqref{eq:equal-radius}.
\end{proof}

For $U=T^p$, $p\ge1$, projecting onto multiples of $p$ and
interlacing covers of the $p$ residue classes give
\begin{equation}\label{eq:iterate-rates}
 N_f^U(n,\tau)\le N_f^T(pn,\tau)\le N_f^U(n,\tau)^p .
\end{equation}
In particular, $\obsmd_U(f)\le p\,\obsmd_T(f)$, so
the approximation property passes to every positive power.

\subsection{An obstruction to separation}\label{subsec:obstruction}
Let $\mathcal A_m$ consist of observables in $C(X,\R^m)$ factoring
through finite-entropy factors, and let $q:X\to Q$ be as in
Lemma~\ref{lem:inv}.

\begin{lemma}\label{lem:obstruction}
For $F\in C(X,\R^m)$,
\[
 \overline{\mathcal A_m}=q^*C(Q,\R^m),\qquad
 \dist(F,\mathcal A_m)=\tfrac12\max_{q(x)=q(y)}\norm{F(x)-F(y)}_\infty .
\]
\end{lemma}

\begin{proof}
After descent to $Q$, the scalar functions form a unital algebra
separating points, by finite joins and the definition of $q$.
Stone--Weierstrass, isometric pullback and finite joins over the
coordinates give the first equality.

Write $D$ for the maximum. The triangle inequality on a fiber gives
the lower bound $D/2$. For $r>D/2$ let $c_z$ be the vector of
midpoints of the coordinate ranges of $F$ on $q^{-1}(z)$.
Since $q$ is closed,
\[
 Q\setminus q\{x:\norm{F(x)-c_z}_\infty\ge r\}
\]
is an open neighborhood of $z$. A partition of unity subordinate to
a finite subcover combines the corresponding $c_z$ into a continuous
map on $Q$ whose pullback approximates $F$ within $r$. Let $r\downarrow D/2$.
\end{proof}

Thus if $\obsmd_T(f)\ge s>0$ on a ball of radius $\delta_*$ about
$F$, Lemma~\ref{lem:approx}(i) gives $\mathrm{mdim}_{\mathrm{M}}(X,T)\ge s$. By
\eqref{eq:factor} the ball misses $\mathcal A_m$, so a single pair
in a fiber of $q$ has $F$-values at least $2\delta_*$ apart.

\section{A filtered perturbation of an observable}\label{sec:perturb}

In this section, we prove the perturbation estimate used to separate an
arbitrary pair of points. We work with an iterate $U=T^p$, $p\ge1$. On a long block
with few large Fourier coefficients, a short list of templates leaves
at most two possible labels at each position. On the other blocks a
random convolution keeps most of the first $n$ values away from a
prescribed set of levels. Filtering the perturbation will let us resolve
the remaining ambiguities in Section~\ref{sec:sep}.

\subsection{Names and filters}\label{subsec:names}
An \emph{interval partition} of $\R$ is a finite family of intervals
\[
 \cP=\{I_1,\ldots,I_r\},\qquad
 \R=\bigsqcup_{i=1}^r I_i.
\]
Each interval is closed on the left and open
on the right whenever the corresponding endpoint is finite.
Write $\cP(s)$ for the unique cell containing $s$. The $\cP$-name
of $z$ for $f\in C(X,\R)$ is $(\cP(f(U^iz)))_{i\in[N]}$. A \emph{rectangle}
of width at most $c$ is a product $\prod_{i\in[N]}L_i$ with
$L_i\subseteq\cP$ and $|L_i|\le c$. Thus a rectangle specifies a list
of at most $c$ possible cells at each position. The names need not
depend continuously on $z$.

Write $\mathbb T=\R/\Z$. We use the same letter $A$ for a smooth
real even symbol on $\mathbb T$ and its operator on $C(X,\R)$,
\[
 Av=\sum_{j\in\Z}\widehat A(j)\,v\circ U^j,\qquad
 L_A=\sum_{j\in\Z}|\widehat A(j)|<\infty.
\]
Composition convolves the coefficient sequences, hence multiplies the
symbols pointwise. In particular, if $A'$ equals one on
$\operatorname{supp} A$, then $A' A=A$.
In this section and the next, word maps use $U$ unless otherwise
specified. For any smooth real even symbol $D$ we have
\begin{equation}\label{eq:filter-rate}
 S_{Dv}^U(\tau)\le S_v^U\bigl(\tau/(4\max\{1,L_D\})\bigr).
\end{equation}
Indeed, fix $\tau>0$ and choose
$J$ with $2\norm v_\infty\sum_{|j|>J}|\widehat D(j)|<\tau/4$.
Cover the $v$-words for $U$ on $[-J,n+J)$ at the indicated input
scale. On each class the terms with $|j|\le J$ in the filtered words
differ by at most $\tau/4$ at every time in $[n]$, and the tails
differ by less than $\tau/4$. Thicken the output classes to open sets
and let $n\to\infty$ with $J$ fixed. Since constant rescaling does
not change the lower exponent,
\begin{equation}\label{eq:filter-exponent}
 \obsmd_U(Dv)\le\obsmd_U(v).
\end{equation}

\subsection{Estimates for a truncated Gaussian convolution}
The proof uses the Fourier coefficients of a finite real sequence of
length $N$ to select one of two estimates. If few coefficients are large,
the possible names are counted directly. Otherwise, a random convolution
makes repeated visits to $R$ unlikely. A single convolution must satisfy
the latter estimate for all such sequences and have bounded operator norm.

Let $K\ge2$ and $n\ge1$ be integers. Put $N=Kn$ and let
$g_0,\ldots,g_{N-n-1}$ be independent standard real Gaussians, with
$g_j=0$ for $N-n\le j<N$. For $w=(w_t)_{t\in[N]}\in\R^N$, define
\begin{equation}\label{eq:conv}
 (L_g w)_t=\frac{1}{\sqrt N}\sum_{j=0}^{N-1}g_j w_{(t+j)\bmod N}
 \qquad(t\in[N]).
\end{equation}
The truncation ensures that $t+j<N$ for every nonzero term with
$t\in[n]$. Hence the first $n$ coordinates of the convolution of
$I_u^{[N]}(z)$ are obtained by evaluating one continuous function
along the orbit. Taking $N=Kn$ much larger than $n$ makes the loss
of covariance from this truncation small, as quantified in
Lemma~\ref{lem:box}.

Write $\norm A_{\op}=\sup_{\norm w_2=1}\norm{Aw}_2$ for the Euclidean
operator norm.

\begin{lemma}\label{lem:op}
There is an absolute constant $c_0>0$ such that
$\Prob\{\norm{L_g}_{\op}\le 2\}\ge e^{-c_0 N}$.
\end{lemma}

\begin{proof}
Let $\mathcal F_{\R}$ be the real orthogonal Fourier transform, using $\sqrt2$ times
the real and imaginary parts of one coefficient per conjugate pair and
keeping the self-conjugate modes. By Fourier diagonalization,
$\norm{L_g}_{\op}=\max_k|\widehat g(k)|\le\norm{\mathcal F_{\R}g}_\infty$.
Take an independent copy $g'$ of $g$. Let $h$ be independent of
$(g,g')$, with independent standard Gaussian entries on the missing $n$
coordinates and zeros elsewhere.
For $E(g,h)=\{\norm{\mathcal F_{\R}(g+h)}_\infty\le1\}$ we have
$\Prob(E(g,h))=c^N$, where $c$ is the probability that a standard real
Gaussian lies in $[-1,1]$. Sharing the same $h$ gives
\[
 \Prob(E(g,h)\cap E(g',h))
 =\E\!\left[\Prob(E(g,h)\mid h)^2\right]\ge c^{2N}.
\]
On this event $\norm{\mathcal F_{\R}(g-g')/\sqrt2}_\infty\le\sqrt2$.
Since $(g-g')/\sqrt2$ has the law of $g$, take $c_0=-2\log c$.
\end{proof}

The next estimate controls the probability that the convolution
lies near specified values at a given set of positions. The exponent
is proportional to the number of these positions.

\begin{lemma}\label{lem:box}
Let $M\ge1$, $0<\rho,\eta<1$, and $K\ge4M^2/(\eta^2\rho)$.
Suppose $w\in[-M,M]^N$ satisfies
\begin{equation}\label{eq:many}
 \#\{k\in[N]:|\widehat w(k)|\ge\eta\}\ge\rho N.
\end{equation}
For every nonempty $I\subseteq[n]$, $m=|I|$, the covariance of
$(L_gw)|_I$ has at least $\rho m/2$ eigenvalues in $[\eta^2\rho/4,\infty)$.
Consequently, for $z\in\R^I$ and $0<s<C_{\rho,\eta}^{-1}$,
\begin{equation}\label{eq:box}
 \Prob\{\norm{(L_gw)|_I-z}_\infty\le s\}
 \le(C_{\rho,\eta}s)^{\rho m/2},
 \qquad C_{\rho,\eta}=\frac{4\sqrt e}{\eta\rho}.
\end{equation}
\end{lemma}

\begin{proof}
First allow all $N$ entries of $g$ to be independent standard Gaussians.
The covariance on all rows has entries
$N^{-1}\sum_{j\in[N]} w_{t+j}w_{t'+j}$ with cyclic indices. Its Fourier
eigenvalues are $|\widehat w(k)|^2$. It dominates $\eta^2P$, where $P$
is the orthogonal projection onto the modes in \eqref{eq:many}.
This projection is real by conjugate symmetry and all its diagonal entries
equal $\rank(P)/N$. Its compression to $I$ satisfies
\[
 0\le P_I\le 1,\qquad \tr P_I=m\,\rank(P)/N\ge\rho m.
\]
Omitting the final $n$ entries of $g$ subtracts a positive semidefinite
matrix $E$ from the compressed covariance, with
$\tr E\le M^2mn/N=M^2m/K$. Thus the truncated covariance $C$ satisfies
\[
 C\ge A:=\eta^2P_I-E,\qquad A\le\eta^2\id.
\]
Let $d$ count the eigenvalues of $A$ that are at least $\eta^2\rho/4$.
Then
\[
 \tfrac34\eta^2\rho m
 \le(\eta^2\rho-M^2/K)m\le\tr A
 \le d\eta^2+\tfrac14\eta^2\rho m.
\]
Hence $d\ge\rho m/2$. By the min--max principle the largest $d$
eigenvalues of $C$ are all at least $\eta^2\rho/4$.

Project onto the span of the corresponding covariance eigenvectors.
The density is bounded by $(2\pi\eta^2\rho/4)^{-d/2}$, and the box
projects into a Euclidean ball of radius $s\sqrt m$. The ball has volume
at most $(s\sqrt{2\pi e m/d})^d$, by integrating a Gaussian.
Multiplication and $m/d\le2/\rho$ give an upper bound of
$(C_{\rho,\eta}s)^d$.
This implies \eqref{eq:box}.
\end{proof}

\subsection{The perturbation estimate}
We use two successive filters. The first restores the frequency
restriction after approximation in $C(X,\R)$. The second restores
it after clipping the random convolution. Only the centers of the
balls need satisfy frequency restrictions, but both estimates must
hold on the entire closed output ball.

\begin{proposition}\label{prop:filtered}
Suppose $(X,U)$ has the approximation property. Let $D,A$ be
smooth real even symbols with $A(0)=1$
and $A=1$ on $\operatorname{supp}D$. Let $\mathcal B$ be an open ball
in $C(X,\R)$ centered at $u_-$ with $Du_-=u_-$. Given
an interval partition $\cP$, a nonempty finite set $R\subset\R$,
$0<\delta<1/4$ and $\gamma>0$, there are an integer $K\ge2$ and
$\tau>0$ such that for every sufficiently large $n$, with $N=Kn$,
there are a decomposition $X=X_G\sqcup X_D$ and an open ball
$\mathcal B'$ of arbitrarily small radius with
$\overline{\mathcal B'}\subset\mathcal B$ satisfying the following.
\begin{enumerate}
\item For every $f\in\overline{\mathcal B'}$ and $z\in X_G$,
\[
 \#\{i\in[n]:\dist(f(U^iz),R)\le\tau\}\le\delta n.
\]
\item The length-$N$ names for $z\in X_D$ and $f\in\overline{\mathcal B'}$
are covered by at most $e^{\gamma N}$ Cartesian products
$\prod_{i\in[N]}L_i$, where $L_i\subseteq\cP$ and $|L_i|\le2$.
\end{enumerate}
The center of $\mathcal B'$ has the form $Dv+Aw$ for some
$v,w\in C(X,\R)$.
\end{proposition}

\begin{proof}
\emph{Step 1. Choice of the observable.}
All words below are for $U$. Choose $0<a<1/16$ so that
$\mathcal B(u_-,4a)\subset\mathcal B$ and every closed interval of
length $6a$ meets at most two cells of $\cP$. Put
$M=\norm{u_-}_\infty+2$. Choose $\eta\in(0,1)$ small enough and then
$\rho\in(0,1/2)$ small enough that $\theta=4\eta^2/a^2<1/2$ and
\[
 H(\rho)+\rho\log(1+2M/\eta)+H(\theta)+\theta\log|\cP|<\gamma.
\]
Fix an integer $K\ge\max\{2,4M^2/(\eta^2\rho)\}$ and set
$\kappa=\rho\delta/(8K)$. By the approximation property choose
$v\in C(X,\R)$ with
\[
 \norm{v-u_-}_\infty<a/\max\{1,L_D\},\qquad
 \obsmd_U(v)<\kappa/4.
\]
Then $u=Dv$ satisfies $\norm{u-u_-}_\infty<a$ and $Au=u$.
By \eqref{eq:filter-exponent}, $\obsmd_U(u)<\kappa/4$.
Thus there are arbitrarily small $\tau\in(0,1)$ with
$S_u^U(\tau)<(\kappa/2)\log(1/\tau)$. For each such $\tau$ and
all sufficiently large $N=Kn$ we have
\begin{equation}\label{eq:good-filter-cover}
 N_u^U(N,\tau)\le\tau^{-\kappa N/2}.
\end{equation}
For each $z\in X$ put $w=(u(U^iz))_{i\in[N]}$. Let $X_G$ consist
of the points whose word $w$ satisfies \eqref{eq:many}, and put
$X_D=X\setminus X_G$.

\medskip
\noindent\emph{Step 2. Rectangles on $X_D$.}
For $z\in X_D$ the symmetric set $J=\{k:|\widehat w(k)|\ge\eta\}$
has size less than $\rho N$, and the discarded coefficients have
norm at most $\eta\sqrt N$. By \eqref{eq:binom} and the symmetric
case of \eqref{eq:templates}, at most
$e^{NH(\rho)}(1+2M/\eta)^{\rho N}$ real templates $w'$ suffice
to approximate all these words within $2\eta\sqrt N$ in Euclidean norm.

Record the template and $E=\{i:|w_i-w'_i|>a\}$, where $|E|\le\theta N$.
For any $f$ with $\norm{f-u}_\infty\le2a$, record its actual labels
on $E$. Off $E$ keep every cell meeting $[w'_i-3a,w'_i+3a]$.
This gives width at most two. The last two records cost at most
$e^{NH(\theta)}|\cP|^{\theta N}$ choices. Our parameter inequality
therefore gives at most $e^{\gamma N}$ rectangles in total,
simultaneously for all such $f$.

\medskip
\noindent\emph{Step 3. Clipping and filtering.}
For each of the arbitrarily small scales chosen in Step~1 put
\[
 Q=\lceil\tau^{-1/3}\rceil,\qquad
 b=\frac{a}{L_A Q},\qquad t_Q=\sum_{|j|>Q}|\widehat A(j)|.
\]
Since $L_A\ge |A(0)|=1$ and the Fourier coefficients decay faster
than every power, $\tau/b=O(\tau^{2/3})$ and
$bt_Q/\tau=O(Q^2t_Q)=o(1)$ as $\tau\to0$.
With $g$ and $L_g$ as in \eqref{eq:conv}, define
\[
 v_g=N^{-1/2}\sum_{j=0}^{N-n-1}g_j\,u\circ U^j,
 \qquad u_*=u+bA([v_g]_Q).
\]
Here $[\,\cdot\,]_Q$ denotes clipping to $[-Q,Q]$. Then
$\norm{u_*-u}_\infty\le bL_AQ=a$. Since $Au=u$ and $A$ commutes
with every power of $U$, we have $Av_g=v_g$. Thus, writing
$r_g=[v_g]_Q-v_g$, we obtain $u_*-u-bv_g=bAr_g$.

Suppose $\norm{L_g}_{\op}\le2$. For every $z\in X$ and $\ell\in\Z$,
the first $n$ entries of $L_g I_u^{[N]}(U^\ell z)$ involve no cyclic
wrap. Consequently
\begin{equation}\label{eq:shifted-energy}
 \sum_{i\in[n]}|v_g(U^{i+\ell}z)|^2\le4M^2N.
\end{equation}
For fixed $z$, at most $(2Q+1)4M^2N/Q^2$ indices $i\in[n]$ have
$r_g(U^{i+j}z)\ne0$ for some $|j|\le Q$. At all other indices only
the tail of the filter contributes. Since $|r_g|\le|v_g|$, the
triangle inequality in $\ell^2([n])$ and \eqref{eq:shifted-energy} give
\[
 \left(\sum_{i\in[n]}\left|
 b\sum_{|j|>Q}\widehat A(j)r_g(U^{i+j}z)\right|^2\right)^{1/2}
 \le 2bM\sqrt N\,t_Q.
\]
Thus the proportion of indices with
$|(u_*-u-bv_g)(U^iz)|>\tau$ is at most
\[
 \frac{4KM^2(2Q+1)}{Q^2}
 +4KM^2\left(\frac{bt_Q}{\tau}\right)^2.
\]
The first term tends to zero because $Q\to\infty$, and the second
by the tail estimate above. Thus for all sufficiently small admissible
$\tau$ this proportion is at most $\delta/2$ and $4Kb^2\le\delta/4$.

\medskip
\noindent\emph{Step 4. One perturbation for all words.}
From each member of a cover as in \eqref{eq:good-filter-cover}
meeting the words from $X_G$, choose a representative $w^*$ from
that intersection before sampling $g$.
The probability that some representative satisfies
\[
 \dist(w_i^*+b(L_gw^*)_i,R)\le5\tau
\]
at $\lceil\delta n/4\rceil$ or more positions in $[n]$ is at most
\[
 \tau^{-\kappa N/2}(2|R|)^n(5C_{\rho,\eta}\tau/b)^{\kappa N}
 \le (C'\tau^{\kappa/6})^N .
\]
Indeed, for each representative prescribe $\lceil\delta n/4\rceil$
positions and their targets. For small enough $\tau$,
$5C_{\rho,\eta}\tau/b<1$, and Lemma~\ref{lem:box} gives an exponent
at least $\rho\lceil\delta n/4\rceil/2\ge\kappa N$. Summing over
these choices gives the first bound. The second follows from
$\tau/b=O(\tau^{2/3})$, with $C'$ independent of $\tau,n$.
Fix one admissible $\tau$ satisfying all preceding requirements
and $C'\tau^{\kappa/6}<e^{-c_0}$. For every sufficiently large
$n$, \eqref{eq:good-filter-cover} and Lemma~\ref{lem:op} now give
\[
 \Prob(\norm{L_g}_{\op}\le2,\ \text{no failure})
 \ge e^{-c_0N}-(C'\tau^{\kappa/6})^N>0.
\]
Choose such a $g$ for this $n$.

Let $\mathcal B'$ have center $u_*$ and radius in $(0,\min\{a,\tau\})$.
For $z\in X_G$ put $w=I_u^{[N]}(z)$ and choose $w^*$ with
$\norm{w-w^*}_\infty<\tau$. Since $\norm{L_g(w-w^*)}_2\le2\tau\sqrt N$,
at most $4b^2N\le\delta n/4$ indices have
$b|(L_g(w-w^*))_i|>\tau$. Outside these and the $\delta n/2$
possible clipping and filtering exceptions, every $f\in\overline{\mathcal B'}$
satisfies
\[
 |f(U^iz)-w_i^*-b(L_gw^*)_i|<4\tau.
\]
A visit within $\tau$ of $R$ there forces a representative visit
within $5\tau$, of which there are fewer than $\delta n/4$.
This proves (i). The center $u_*=Dv+bA([v_g]_Q)$ has the asserted
form. Since $\norm{u_*-u}_\infty\le a$ and $\norm{u-u_-}_\infty<a$,
the closed ball lies in $\mathcal B$ and each $f$ in it satisfies
$\norm{f-u}_\infty\le2a$. Thus Step~2 gives (ii).
\end{proof}

\section{Small-entropy separation}\label{sec:sep}

In this section, we prove small-entropy separation under the
approximation property. We first concatenate covering rectangles at
two lengths and then resolve the remaining label ambiguities in a
low-dimensional subspace.

\subsection{Counting names and continuous coding}
For the action of $U$, fix interval partitions on $m$ coordinates
and a nonempty family $\mathcal F\subset C(X,\R^m)$. A rectangle
of width at most $c$ allows at most $c$ cells at each scalar position
$(t,j)$. Write $C(\ell,E)$ for the minimum number of such rectangles
covering the union of the length-$\ell$ names over $x\in E$ and
$f\in\mathcal F$. Thus the same cover must work for the entire family.
For $c=1$ the count is the number of distinct names in this union.
Put $C(\ell)=C(\ell,X)$ and $C(0)=1$.

\begin{lemma}\label{lem:two-length-concatenation}
\leavevmode
\begin{enumerate}
\item The limit $h=\lim_{\ell\to\infty}\ell^{-1}\log C(\ell)$ equals
$\inf_{\ell\ge1}\ell^{-1}\log C(\ell)$. For every $\zeta>0$ there
is a $K_\zeta\ge1$ with $C(\ell)\le K_\zeta e^{(h+\zeta)\ell}$ for all $\ell$.
\item Suppose $X=X_G\sqcup X_D$ and for some $1\le n\le N$ and $a\ge0$,
\[
 C(n,X_G)\le e^{an},\qquad C(N,X_D)\le e^{aN}.
\]
Then $h\le a+(\log 2)/n$.
\item Suppose each active cell splits into $B$ active children and
one inactive child, and inactive cells remain unchanged. In a rectangle
of width $c$ on $d$ scalar positions, refinements with at most $r$
active positions are covered by at most
\[
 \sum_{i=0}^{\min(d,\lfloor r\rfloor)}\binom di B^i
\]
rectangles of width $c$. All refinements lie in a single rectangle
of width at most $c(B+1)$.
\end{enumerate}
\end{lemma}

\begin{proof}
A suffix starting at time $t$ is a name for the same $f$ at $U^t x$.
Concatenation therefore gives $C(t+\ell)\le C(t)C(\ell)$.
Subadditivity proves (i), with $K_\zeta$ absorbing the finitely many
short lengths.

For (ii), split after $n$ or $N$ symbols according to the starting point.
For $\ell\ge N$ this gives
\[
 C(\ell)\le e^{an}C(\ell-n)+e^{aN}C(\ell-N).
\]
With $b=a+(\log2)/n$, the recurrence for $e^{-b\ell}C(\ell)$ has
coefficients summing to $1/2+2^{-N/n}\le1$. Induction bounds this
sequence by its maximum over $\ell<N$.

For (iii), record the active positions of the refined name and their
active child indices. At a recorded position keep the indicated child
of each active candidate and discard inactive candidates. Elsewhere
keep each inactive candidate and the unique inactive child of each
active candidate. No list grows. Keeping all children instead gives
the last bound.
\end{proof}

The following coding depends only on the branching numbers. We use
two active children here and a variable number in Section~\ref{sec:optimal}.

\begin{lemma}\label{lem:compression}
Fix $\kappa\ge1$ and start with the interval partition
$\cP_{\kappa-1}=\{(-\infty,0),[0,1),[1,\infty)\}$, with only $[0,1)$
active. At each stage $k\ge\kappa$ form $\cP_k$ by subdividing each
active cell into finitely many intervals, exactly $b_k\ge2$ of
which are active. Leave all inactive cells unchanged. Adjacent active
children may share an endpoint. Put $Q_{\kappa-1}=1$ and
$Q_k=\prod_{i=\kappa}^k b_i$. There is a continuous nondecreasing
function $\varphi:\R\to[0,1]$ equal to zero on $(-\infty,0]$ and to
one on $[1,\infty)$ such that
\[
 \sup_{s,t\in I}|\varphi(s)-\varphi(t)|\le Q_k^{-1}
 \qquad(k\ge\kappa,\ I\in\cP_k).
\]
\end{lemma}

\begin{proof}
Start with $\varphi_{\kappa-1}(t)=\max\{0,\min\{t,1\}\}$.
On the closure of each active parent at stage $k$, distribute its
increase $Q_{k-1}^{-1}$ equally among the $b_k$ active children.
Make $\varphi_k$ affine on each such child and constant on all gaps.
Keep the old endpoint values and leave the function unchanged
elsewhere. Since $b_k/Q_k=1/Q_{k-1}$, the prescriptions agree at
shared endpoints and give a continuous nondecreasing function.
For $l\ge k$, $\varphi_l$ agrees with $\varphi_k$ on inactive cells
of $\cP_k$ and at both endpoints of every active cell. On each active
cell both functions therefore take values in the same interval of
length $Q_k^{-1}$. Thus $\norm{\varphi_l-\varphi_k}_\infty\le Q_k^{-1}$.
Since $Q_k\to\infty$, the uniform limit has all the stated properties.
\end{proof}

\subsection{Resolving the ambiguity of a rectangle}
Periodizing an orbit segment can introduce frequencies outside the
support of the symbol. The following lemma controls this effect by
correcting a bounded number of coordinates at the ends of the segment.

\begin{lemma}\label{lem:window}
Let $U$ be a homeomorphism of $X$ and let $A$ be a smooth real even
symbol supported in an arc of length less than $\lambda/2$, where
$0<\lambda<1/2$. Suppose $f\in C(X,\R)$ satisfies $Af=f$ for the
operator defined using $U$. For every $e>0$ there is $m_0(e)$ such
that for each $m\ge m_0(e)$ there is a real subspace
$V_{m,e}\subseteq\R^m$ with
\[
 \dim V_{m,e}\le\lambda m,\qquad
 \sup_{z\in X}\dist_\infty\big((f(U^iz))_{i\in[m]},V_{m,e}\big)<e/2.
\]
\end{lemma}

\begin{proof}
Fix $e>0$ and choose $Q$ with
$2\norm f_\infty\sum_{|j|>Q}|\widehat A(j)|<e/2$.
For $m>2Q$ define the cyclic filter on $\R^m$ by
\[
 (R_mw)_i=\sum_{j\in\Z}\widehat A(j)w_{(i+j)\bmod m}.
\]
Its Fourier multipliers are $A(k/m)$ for $k\in[m]$. At most
$\lambda m/2+2$ grid points lie in the supporting arc, and each
conjugate pair contributes two real dimensions. Thus the same
bound holds for the real rank of $R_m$.

For $w=(f(U^iz))_{i\in[m]}$ and $Q\le i<m-Q$, the terms with
$|j|\le Q$ agree with those of $(Af)(U^iz)$. Hence
\[
 |w_i-(R_mw)_i|\le 2\norm f_\infty\sum_{|j|>Q}|\widehat A(j)|<e/2.
\]
Let $V_{m,e}$ be the sum of the range of $R_m$ and the span of the
first and last $Q$ coordinate axes. This allows us to match $w$
exactly at the ends while keeping the interior entries of $R_mw$.
The error bound is uniform in $z$ and the same space works for
all $z$. Since $Q$ is fixed, $\dim V_{m,e}\le\lambda m/2+2+2Q
\le\lambda m$ for all sufficiently large $m$.
\end{proof}

\begin{lemma}\label{lem:regions}
Let $e>0$ and $0<\lambda<c$ for an integer $c\ge1$. Suppose that
each word in $\mathcal W\subset\R^m$ has distance less than $e/2$
in the sup norm from a common subspace $V$ of dimension at most $\lambda m$.
Suppose the $\cP$-names of these words are covered by $C$ rectangles
of width at most $c$. Let $\varphi:\R\to[0,1]$ be uniformly continuous
with modulus of continuity $\omega$ and oscillation at most $\Delta$
on each cell. For $\rho>\Delta+2\omega(2e)$, the coordinatewise
images of the words under $\varphi$ admit an open cover of mesh
less than $\rho$ and cardinality at most
\[
 C\exp\big(2cmH(\lambda/(2c))\big).
\]
\end{lemma}

\begin{proof}
Fix a covering rectangle. Enlarge every candidate interval $I$ to
$\{t:\dist(t,I)<e\}$. In each position the finite endpoints of these
enlargements define at most $2c$ affine hyperplanes in $V$. Discard
empty or whole-space intersections, whose comparisons are constant.
The remaining hyperplanes cut $V$ into at most
\[
 \sum_{j=0}^{\dim V}\binom{2cm}{j}\le\exp\big(2cmH(\lambda/(2c))\big)
\]
open regions by \eqref{eq:binom}. Indeed each new hyperplane adds
at most the number of regions induced on it by the previous ones,
giving the sum by induction.

For each covered word choose an approximant in $V$ and perturb it
off all proper hyperplanes while keeping the error below $e$.
Assign the word to the region containing this point. In each used
region fix the cells of one assigned word. Every approximant in
the region belongs coordinatewise to the enlargements of these
cells, since all endpoint comparisons are constant there. Hence
every assigned word lies within $2e$ of those cells coordinatewise.
After applying $\varphi$, each class has diameter at most
$\Delta+2\omega(2e)<\rho$. Thickening the classes proves the claim.
\end{proof}

\subsection{Separation of an arbitrary pair}
\begin{proposition}\label{prop:small-separation}
If $(X,T)$ has the approximation property, then for every pair of
distinct points $x,y\in X$ and every $\eps>0$ there is a factor map
$\pi$ such that
\[
 \pi(x)\ne\pi(y),\qquad \htop(\pi)<\eps.
\]
\end{proposition}

\begin{proof}[Proof of Proposition~\ref{prop:small-separation}]
Choose $p\ge1$ so that the orbits of $x$ and $y$ under $U=T^p$
are disjoint. For different $T$-orbits take $p=1$. On a common
finite orbit take its period, and on a common infinite orbit with
$y=T^dx$ take $p>|d|$. In the last case $d$ is not a multiple of $p$.
By \eqref{eq:iterate-rates}, $(X,U)$ has the approximation property.

\medskip
\noindent\emph{Step 1. Keeping the observable in a narrow frequency band.}
Choose $\lambda\in(0,1/2)$ such that $12H(\lambda/12)<\eps/3$, and
choose $\gamma>0$ and $\delta_k\in(0,1/4)$ with
\[
 \gamma+\sum_{k\ge1}\big(H(\delta_k)+(2+\log2)\delta_k\big)<\eps/3.
\]
Let $\chi_0,\chi_1,\ldots,\chi_\infty$ be smooth real even Fourier multipliers which
are equal to $1$ near the origin, satisfy $\chi_{k+1}=1$ on
$\operatorname{supp}\chi_k$, and for which $\chi_\infty=1$ on every
$\operatorname{supp}\chi_k$. We choose their nested supports so that
$\operatorname{supp}\chi_\infty$ is contained in an arc of length less
than $\lambda/2$.
Such cutoffs exist by taking nested closed arcs about zero, each in
the interior of the next, all inside a smaller arc on which $\chi_\infty=1$.
Choose $J$ so large that $3\sum_{|j|>J}|\widehat\chi_0(j)|<1/4$.
The two finite sets $\{U^jx:|j|\le J\}$ and $\{U^jy:|j|\le J\}$
are disjoint. Choose $g\in C(X,[-1,2])$ taking the values $2$ and
$-1$ on them, respectively. Since $\sum_j\widehat\chi_0(j)=1$,
the function $u_0=\chi_0 g$ differs from these values at $x,y$ by
less than $1/4$. Thus every $f\in\mathcal B_0=\mathcal B(u_0,1/4)$
satisfies $f(x)>1$ and $f(y)<0$.

\medskip
\noindent\emph{Step 2. Counting one refinement at a time.}
Start with $\cP_0=\{(-\infty,0),[0,1),[1,\infty)\}$, with only
$[0,1)$ active. At level $k$ use Lemma~\ref{lem:two-length-concatenation}
with width six, partition $\cP_k$ and family $\overline{\mathcal B_k}$.
Denote the counts by $C_k(\ell,E)$ and $C_k(\ell)$ and their growth
rate on $X$ by $h_k$. Since $\cP_0$ has three cells, $C_0(\ell)=1$
and $h_0=0$.

At stage $k\ge1$ apply Proposition~\ref{prop:filtered} to
$\mathcal B_{k-1}$ with $D=\chi_{2k-1}$, $A=\chi_{2k}$,
$\cP=\cP_{k-1}$, $\delta=\delta_k$ and $R$ the left endpoints of
the active cells. Initially $\chi_1u_0=u_0$. Each new center
$u_k=\chi_{2k-1}v+\chi_{2k}w$ is fixed by both $\chi_{2k+1}$ and
$\chi_\infty$, as required for the induction.
Once $K$ and $\tau$ are given, take $n$ so large that
\[
 n^{-1}\log C_{k-1}(n)\le h_{k-1}+\delta_k,\qquad
 (\log2)/n\le\delta_k .
\]
This is possible by part (i) of the lemma, using only the preceding
ball and partition. Write $N=Kn$ and take the output ball
$\mathcal B_k$ of radius less than $2^{-k}$ with
$\overline{\mathcal B_k}\subset\mathcal B_{k-1}$.
Split each active $[c,d)$ into intervals of lengths $h,h,d-c-2h$
with $0<2h<\min\{\tau,d-c\}$. Only the first two children are active.
Keep all inactive cells unchanged to obtain $\cP_k$.

On $X_G$ every active child lies within $\tau$ of its parent's left
endpoint, so Proposition~\ref{prop:filtered}(i) bounds the number
of active positions by $\delta_k n$. The old rectangles cover the
coarse names for the entire new closed ball by nesting.
Part (iii) of the lemma and \eqref{eq:binom} give
\[
 C_k(n,X_G)\le C_{k-1}(n)
 \sum_{i\le\delta_kn}\binom ni2^i
 \le C_{k-1}(n)e^{n[H(\delta_k)+\delta_k\log2]}.
\]
On $X_D$, Proposition~\ref{prop:filtered}(ii) covers the coarse names
jointly by $e^{\gamma N}$ rectangles of width two. Keeping all three
children of each active candidate gives width at most $2\cdot3=6$,
so $C_k(N,X_D)\le e^{\gamma N}$. Part (ii) of the lemma now yields
\[
 h_k\le\max\{h_{k-1}+\delta_k+H(\delta_k)+\delta_k\log2,\gamma\}
       +\delta_k.
\]
Consequently $\sup_k h_k\le\gamma+\sum_{k\ge1}
[H(\delta_k)+(2+\log2)\delta_k]<\eps/3$.

The nested closed balls have a unique common point $f=\lim_k u_k$.
Boundedness of the filter gives $\chi_\infty f=f$, and every
level-$k$ cover just constructed applies to this $f$.

\medskip
\noindent\emph{Step 3. Covering the coded words.}
Apply Lemma~\ref{lem:compression} with $\kappa=1$ and $b_k=2$ to the partitions
$\cP_k$. The resulting function $\varphi$ has oscillation at most
$2^{-k}$ on each cell of $\cP_k$. Write $\omega$ for its modulus of
continuity. Given an output scale $\rho>0$, fix $k$ and then $e>0$
so that $2^{-k}+2\omega(2e)<\rho$.

Put $F=\varphi\circ f$. With $k$ and $e$ fixed,
Lemma~\ref{lem:window} applied to $\chi_\infty$ gives the required
subspace for all length-$m$ words of $f$ as soon as $m$ is large.
Lemma~\ref{lem:regions} with $c=6$ and $\Delta=2^{-k}$ yields
\[
 N_F^U(m,\rho)\le C_k(m)\exp\big(12mH(\lambda/12)\big).
\]
Letting $m\to\infty$ and using submultiplicativity of $C_k$ gives
$S_F^U(\rho)\le h_k+12H(\lambda/12)$.

\medskip
\noindent\emph{Step 4. Returning to $T$.}
Let $\pi_U(z)=(F(U^jz))_{j\in\Z}$. By \eqref{eq:word-entropy},
\[
 \htop(\pi_U)=\lim_{\rho\to0}S_F^U(\rho)
 \le\sup_k h_k+12H(\lambda/12)<\eps.
\]
We have $F(x)=1$ and $F(y)=0$. Lemma~\ref{lem:lift} therefore
gives a factor of $(X,T)$ separating $x,y$ with entropy less than
$\eps$.
\end{proof}

\begin{corollary}\label{cor:small-mdim}
For any system $(X,T)$, distinct $x,y\in X$ and $\eta>0$, there
is a factor $(Y,S)$ separating $x,y$ with $\mathrm{mdim}_{\mathrm{M}}(Y,S)<\eta$.
\end{corollary}

\begin{proof}
Take $0<\lambda<\min\{\eta,1/2\}$. As in the proof of
Proposition~\ref{prop:small-separation}, choose $U=T^p$ and construct
$u_0=\chi_0g$. These steps require only $x\ne y$.
Then $u_0(x)\ne u_0(y)$ and $\chi_\infty u_0=u_0$. For fixed
$0<\tau<1$, Lemma~\ref{lem:window} approximates every length-$n$
$U$-word of $u_0$ within $\tau/8$ in a common subspace of dimension
at most $\lambda n$ for large $n$. The approximants have sup norm
at most $\norm{u_0}_\infty+1$. By volume comparison this ball admits
a $\tau/8$-net of at most $(C/\tau)^{\lambda n}$ points. Words
assigned to one net point have diameter at most $\tau/2$. Thus
\eqref{eq:iterate-rates} gives
\[
 N_{u_0}^T(pn,\tau)\le N_{u_0}^U(n,\tau)^p\le(C/\tau)^{p\lambda n}.
\]
Set $(Y,S)=(Y_{u_0},\sigma)$. The factor map $z\mapsto(u_0(T^jz))_{j\in\Z}$ separates $x$ and $y$ at coordinate zero.
By Lemma~\ref{lem:rates}(iv), $\mathrm{mdim}_{\mathrm{M}}(Y,S)\le\lambda<\eta$.
\end{proof}

\section{Entropy interpolation and finite-entropy factors}\label{sec:intermediate}

\subsection{Separation and entropy interpolation}\label{subsec:interpolation}

\begin{proposition}\label{prop:separation-interpolation}
A system has the small-entropy separation property if and only if it
has entropy interpolation with separation.
\end{proposition}

\begin{proof}
Suppose first that $(X,T)$ has the small-entropy separation property.
For every $\eta>0$ the countable selection argument in
Section~\ref{subsec:joins} gives a sequence $(\psi_i)_{i\ge1}$
of factor maps of entropy less than $\eta$ whose join is a
conjugacy, adding point factors if needed.

Now fix a factor map $\pi:X\to Y$, a countable set $F\subseteq X$ and
a finite $t$ with $\htop(Y)<t\le\htop(X)$. If $t=\htop(X)$, take
$\alpha=\id_X$ and $\beta=\pi$. Assume $t<\htop(X)$. We first
separate $F$ while keeping the entropy strictly below $t$. Put
$\Delta=t-\htop(Y)>0$. Enumerate the unordered pairs of distinct
points of $F$ by consecutive indices $i$ starting at one. For each
pair choose a factor map $\theta_i$ separating it with
$\htop(\theta_i)<\Delta 2^{-i-1}$. Let $\pi_0$ be the join of $\pi$
and all these maps, with $\pi_0=\pi$ if there are no pairs. Then
$\pi_0$ is injective on $F$, and \eqref{eq:binary-join} and
\eqref{eq:join} give
\[
 \htop(\pi_0)\le\htop(Y)+\sum_i\htop(\theta_i)
 \le\htop(Y)+\Delta/2<t.
\]

Given $\pi_{j-1}$ of entropy less than $t$, choose the sequence
$(\psi_i)_{i\ge1}$ above with $\eta=2^{-j}$. Set
\[
 \lambda_0=\pi_{j-1},\qquad
 \lambda_i=\lambda_{i-1}\vee\psi_i\quad(i\ge1).
\]
The full join separates points, so \eqref{eq:join} gives
$\htop(\lambda_i)\uparrow\htop(X)$, possibly infinite. All finite
joins here have finite entropy, and \eqref{eq:binary-join} bounds
each increment by $\htop(\psi_i)<2^{-j}$.
Let $i$ be the first index with $\htop(\lambda_i)\ge t$ and set
$\pi_j=\lambda_{i-1}$. Then $\pi_j$ extends $\pi_{j-1}$ and
\[
 t-2^{-j}<\htop(\pi_j)<t.
\]
Let $\alpha:X\to W$ be the join of all $\pi_j$, $j\ge0$. Each
finite initial join is conjugate to its last factor by projection,
so \eqref{eq:join} gives $\htop(W)=\sup_j\htop(\pi_j)=t$.
Projection onto the $\pi_0$ coordinate followed by projection onto
$Y$ gives $\beta:W\to Y$ with $\beta\circ\alpha=\pi$. The map
$\alpha$ retains the injectivity of $\pi_0$ on $F$.

Conversely, suppose that $X$ has entropy interpolation with separation.
If $\htop(X)=0$, the identity factor separates all points. Otherwise,
given $x\ne y$ and $\eps>0$, apply interpolation to the point factor,
$F=\{x,y\}$ and $0<t<\min\{\eps,\htop(X)\}$. The resulting factor
separates $x,y$ and has entropy less than $\eps$.
\end{proof}

\begin{proof}[Proof of Theorem~\ref{thm:zero}]
Lemma~\ref{lem:approx}(i) gives (i)$\Rightarrow$(iii), and
Proposition~\ref{prop:small-separation} gives (iii)$\Rightarrow$(v).
By Lemma~\ref{lem:inv}, (v) implies (iv), which in turn implies
(ii). Since $\lowmd\le\upmd$, (ii) implies (i).
Proposition~\ref{prop:separation-interpolation} gives
(v)$\Leftrightarrow$(vi).

By Lemma~\ref{lem:obstruction}, the closure in (vii) is
$q^*C(Q,\R)$. This equals $C(X,\R)$ exactly when $q$ is injective,
equivalently when (iv) holds by Lemma~\ref{lem:inv}.
\end{proof}

\begin{proof}[Proof of Corollary~\ref{cor:intermediate}]
Since $\htop(X)<\infty$, \eqref{eq:factor} gives the approximation
property. By (iii)$\Rightarrow$(vi) in Theorem~\ref{thm:zero},
every $t$ with $\htop(Y)<t\le\htop(X)$ is realized with injectivity
on any prescribed countable set. For $t=\htop(Y)$ take $W=Y$ and
$\alpha=\pi$.
\end{proof}

\begin{remark}
Including $t=\htop(Y)$ in Definition~\ref{def:interpolation-separation}
would characterize zero entropy. Applied to the point factor and
two-point sets, it gives a separating family of zero-entropy factors.
A countable subfamily suffices, so \eqref{eq:binary-join} and
\eqref{eq:join} give $\htop(X)=0$. Conversely, the identity works
when $\htop(X)=0$.
\end{remark}

\subsection{Finite entropies of intermediate factors}\label{subsec:finite-spectrum}
 Let $q:X\to Q$ be the factor map from Lemma~\ref{lem:inv}, and let
$T_Q:Q\to Q$ be the induced homeomorphism determined by
$T_Q\circ q=q\circ T$. By Theorem~\ref{thm:zero}, $(Q,T_Q)$ is the largest
factor of $(X,T)$ with $\mathrm{mdim}_{\mathrm{M}}(Q,T_Q)=0$.
Indeed, it is an inverse limit of finite-entropy systems, and every
coordinate of any such factor of $X$ descends to $Q$.
    Its entropy $\Hfin(X)$ may be infinite.

\begin{corollary}\label{cor:finite-spectrum}
For every finite-entropy factor map $\pi:X\to Y$, the set of finite
entropies of intermediate factors of $\pi$ is
\[
 [\htop(Y),\Hfin(X)]\cap[0,\infty).
\]
For each finite $t$ with $\htop(Y)<t\le\Hfin(X)$ and each countable
$F\subseteq X$, the map from $X$ to an intermediate factor of entropy
$t$ can be chosen injective on $F$ if and only if $q|_F$ is injective.
\end{corollary}

\begin{proof}
Every finite-entropy intermediate factor map factors through $q$,
giving the upper bound and the necessity of injectivity of $q|_F$.
The target $Y$ realizes the lower endpoint. Write $\pi=\pi'\circ q$.
For any finite $t$ strictly above $\htop(Y)$ and at most
$\htop(Q)$, apply Theorem~\ref{thm:zero}(vi) to $\pi':Q\to Y$
and $q(F)$. Composing the resulting map with $q$ realizes $t$ and
preserves injectivity on $F$ whenever $q|_F$ is injective.
Taking $F=\varnothing$ gives the whole stated interval.
\end{proof}

\begin{numbereddefinition}\label{def:ordinary-interpolation}
A system $(X,T)$ has \emph{entropy interpolation for intermediate
factors} if, for every factor map $\pi:X\to Y$ and every extended
real number $t\in[\htop(Y),\htop(X)]$, there is an intermediate
factor of $\pi$ with topological entropy $t$.
\end{numbereddefinition}

We call this \emph{ordinary entropy interpolation}. Since $Y$ and $X$
realize the endpoints, this amounts to omitting injectivity in
Definition~\ref{def:interpolation-separation}. Lindenstrauss~\cite[p.~228]{Lin99}
observed that small-entropy separation implies ordinary interpolation.

\Needspace{6\baselineskip}
\begin{proposition}\label{prop:interpolation-hfin}
Let $(X,T)$ be a dynamical system.
\begin{enumerate}
\item $X$ has entropy interpolation for intermediate factors if and only
if $\Hfin(X)=\htop(X)$.
\item $X$ has factors of arbitrarily small positive entropy if and only
if $\Hfin(X)>0$.
\end{enumerate}
\end{proposition}

\begin{proof}
For (i), interpolation over the point factor realizes every finite
$t\le\htop(X)$ with $t\ge0$, giving $\Hfin(X)=\htop(X)$. Conversely,
Corollary~\ref{cor:finite-spectrum} gives all required finite values
and $X$ realizes the infinite endpoint whenever present.
For (ii), a positive finite entropy forces $\Hfin(X)>0$, and if
$\Hfin(X)>0$ we apply the same corollary over the point factor with
$0<t<\min\{\eps,\Hfin(X)\}$.
\end{proof}

Allowing zero entropy in (ii) but requiring nontrivial factors
amounts to asking for one nontrivial finite-entropy factor, by (ii).

\section{Orbit averages and zero mean dimension}
\label{sec:dimension}

In this section, we prove a criterion for zero mean dimension based on
orbit averages. This criterion will be used in the construction of
Section~\ref{sec:attachment}.

\begin{definition}
Following Downarowicz and Weiss~\cite[Definition~4.5]{DW}, we call
$(X,T)$ \emph{uniform} if for every $f\in C(X,\R)$ there exists
$\bar f\in C(X,\R)$ such that
\[
 \lim_{N\to\infty}\norm{A_N f-\bar f}_\infty=0,
 \qquad\text{where}\qquad
 A_N f(x)=\frac1N\sum_{t\in[N]} f(T^t x).
\]
We call this property \emph{uniformity}.
\end{definition}

The limit $\bar f$ need not be constant. For instance, $(X,\id)$ is
uniform with $\bar f=f$ for every $f$, yet it is uniquely ergodic only
when $X$ is a singleton.

For the construction in Section~\ref{sec:attachment}, it suffices to compare averages over an
orbit segment and over an initial segment of
fixed relative length. The sequence of lengths is chosen independently
of the observable and the proportion.

\begin{lemma}\label{lem:uniform}
Let $(X,T)$ be a dynamical system. Suppose there are integers
$N_j\to\infty$ such that for every $f\in C(X,\R)$ and every $0<a<1$,
\begin{equation}\label{eq:prefix}
 \lim_{j\to\infty}
 \norm{A_{\lfloor aN_j\rfloor}f-A_{N_j}f}_\infty=0.
\end{equation}
Then every factor of $X$, including $X$ itself, has zero mean
dimension. In particular this holds for every uniform system.
\end{lemma}

\begin{proof}
Every factor inherits \eqref{eq:prefix} along the same sequence,
since pullback preserves the uniform norm and commutes with averaging.
It suffices to treat $X$. Write $N=N_j$. We first show that for every continuous
$H:[0,1]\times X\to\R$, uniformly in $x\in X$,
\begin{equation}\label{eq:clock}
 \frac1N\sum_{t\in[N]} H(t/N,T^t x)
 =\frac1N\sum_{t\in[N]}\int_0^1 H(s,T^t x)\,ds+o(1).
\end{equation}
Indeed, for $H(s,y)=\mathbf 1_{[0,a)}(s)f(y)$ with $0<a\le1$, the
difference between the two averages equals
\[
 a\big(A_{\lfloor aN\rfloor}f(x)-A_N f(x)\big)
 +O(\norm f_\infty/N).
\]
This tends to zero by \eqref{eq:prefix} for $a<1$, and the difference
is zero for $a=1$. To approximate a general continuous $H$, choose
$0=a_0<a_1<\cdots<a_J=1$ such that
\[
 |H(s,y)-H(a_\ell,y)|<\delta
 \qquad(s\in[a_\ell,a_{\ell+1}),\ y\in X).
\]
The step function
$\sum_{\ell=0}^{J-1}\mathbf 1_{[a_\ell,a_{\ell+1})}(s)H(a_\ell,y)$
then differs from $H(s,y)$ by at most $\delta$ on
$[0,1)\times X$. Each summand is a difference of two functions of the
form $\mathbf 1_{[0,a)}(s)f(y)$. This proves \eqref{eq:clock}.

Fix a finite open cover $\alpha=\{U_1,\ldots,U_q\}$ of $X$ and a
subordinate partition of unity $(\varphi_i)_{i=1}^q$. Put $s_0=0$ and
$s_i=\sum_{\ell=1}^i\varphi_\ell$. For $t\in[N]$ put
\[
 G_{t,i}(x)=\min\{1,\max\{0,Ns_i(T^t x)-t\}\}
 \qquad(0\le i\le q).
\]
These coordinates increase from $G_{t,0}=0$ to $G_{t,q}=1$.
A positive difference $G_{t,i}-G_{t,i-1}$ forces
$\varphi_i(T^t x)>0$, hence $T^t x\in U_i$. Thus each fiber of
$G=(G_{t,i})_{t\in[N],\,1\le i<q}$ lies in a member of $\alpha^{[N]}$.

Let $r_N$ be the maximum number of coordinates of $G(x)$ strictly
between zero and one. Each such coordinate satisfies
$|s_i(T^t x)-t/N|\le1/N$. For fixed $\eta>0$ the function
$H_i(s,y)=(1-|s-s_i(y)|/\eta)_+$ has integral at most $\eta$ in $s$.
Summing \eqref{eq:clock} over $1\le i<q$ gives
\[
 (1-1/(N\eta))r_N/N\le(q-1)\eta+o(1).
\]
Letting $j\to\infty$ and then $\eta\to0$ gives $r_N=o(N)$.
The image lies in the $r_N$-skeleton of $[0,1]^{N(q-1)}$.
Lemma~\ref{lem:cover-dimension}(i) yields
$D(\alpha^{[N]})\le r_N$, hence $\mathrm{mdim}(X,T)=0$. For uniform
systems take $N_j=j$.
\end{proof}

\section{A subshift with zero mean dimension and uniformly
positive lower metric mean dimension}
\label{sec:periodic}

\begin{proposition}\label{prop:main-construction}
For every integer $m\ge2$ and $0<b\le1/16$ there is a uniform
subshift $(X,\sigma)$ of $([-1,1]^m)^\Z$ with dense periodic points,
\[
 \mdim(X,\sigma)=0,\qquad \mathrm{mdim}_{\mathrm{M}}(X,\sigma)\ge (m-1)(1-2b).
\]
There are $x^-,x^+\in X$ with
$\norm{x^-_0-x^+_0}_\infty\ge\frac12\sqrt{b/(2m)}$ identified by
every finite-entropy factor map.
\end{proposition}

This already answers both versions of the dynamical
Pontryagin--Schnirelmann problem negatively. The common pair also
rules out an inverse limit of finite-entropy systems by
Lemma~\ref{lem:inv}. Section~\ref{sec:attachment} transfers the
obstruction to every nontrivial factor of a subshift over the unit interval.

\subsection{Uniformity of the subshift}
Fix an integer $m\ge2$ and $0<b\le1/16$. Let $\sigma$ be the left
shift on $Y=([-1,1]^m)^\Z$. Choose a dense sequence $(g_j)_{j\ge1}$
in $C(Y,\R)$ with $g_1(y)=\norm{y_0}_\infty^2$, and put
$\beta_j=b\,2^{-j}$. For each prime $p\ge17$ define
\begin{equation}\label{eq:Kp}
 K_p=\left\{x\in Y:\sigma^p x=x,\quad
    \widehat{I_{g_j}^{[p]}(x)}(k)=0
    \ \text{for all }j\ge1,\ 1\le k\le\lfloor p\beta_j\rfloor\right\}.
\end{equation}
Only finitely many equations occur for each $p$. Each $K_p$ is compact,
shift invariant and contains every constant sequence. Thus
\[
 X=\overline{\bigcup_{\substack{p\ge17\\p\ {\rm prime}}}K_p}
\]
is a subshift with dense periodic points. The choice of $g_1$ turns
a single entry of sup norm one into an energy bound on the whole
period. This will exclude the zero polynomial in Lemma~\ref{lem:lines}.

\begin{proposition}\label{prop:averages}
The subshift $(X,\sigma)$ is uniform and $\mdim(X,\sigma)=0$.
Moreover, if $x\in K_p$ and $\max_{t\in[p]}\norm{x_t}_\infty=1$, then
\[
 \sum_{t\in[p]}\norm{x_t}_2^2\ge p\beta_1.
\]
\end{proposition}

\begin{proof}
Fix $j$ and write $\beta=\beta_j$ and $s_+=\max\{s,0\}$. On $\R/\Z$
the triangular function has the absolutely convergent Fourier series
\[
 \left(1-\frac{\dist(\theta,0)}{\beta}\right)_+
 =\sum_{a\in\Z}c_a e^{2\pi i a\theta},\qquad
 c_a=\frac1\beta\left|\int_{-\beta/2}^{\beta/2}e^{2\pi i a t}\,dt\right|^2.
\]
Indeed, it is the convolution of the indicator of $[-\beta/2,\beta/2]$
with itself divided by $\beta$. Thus $c_a\ge0$, $\sum_a c_a=1$ and
$c_0=\beta$. Put $H_j=\sum_a c_a g_j\circ\sigma^a$. On a $p$-periodic
orbit this convolution multiplies the Fourier coefficient at $k$ by
the triangular function evaluated at $k/p$. By \eqref{eq:Kp} and
conjugate symmetry, on $K_p$ only the constant mode survives.
If $\lfloor p\beta\rfloor=0$, the support of the multiplier already
contains no nonzero grid frequency. Hence
$H_j=A_p g_j$ on $K_p$. Since $\sigma^p=\id$ on $K_p$,
\[
 H_j\circ\sigma=A_p(g_j\circ\sigma)=A_p g_j=H_j
 \qquad\text{on }K_p.
\]
Continuity and density therefore give $H_j\circ\sigma=H_j$ on $X$.
Using $A_N H_j=H_j$ on $X$, we obtain
\[
 \norm{A_N g_j-H_j}_\infty
 \le\sum_{a\in\Z}c_a\norm{A_N g_j-A_N(g_j\circ\sigma^a)}_\infty
 \le 2\norm{g_j}_\infty\sum_{a\in\Z}c_a\min\{1,|a|/N\}\to0.
\]
The restrictions of the $g_j$ are dense in $C(X,\R)$ by the Tietze
extension theorem. Since the averages are contractions, $(X,\sigma)$
is uniform. Lemma~\ref{lem:uniform} gives $\mdim(X,\sigma)=0$.

Finally, if $\norm{x_t}_\infty=1$ for some $t\in[p]$, the term $a=0$
in $H_1(\sigma^t x)$ gives
\[
 \frac1p\sum_{h\in[p]}\norm{x_h}_2^2
 \ge A_p g_1(x)=H_1(\sigma^t x)\ge\beta_1.
\]
\end{proof}

\subsection{Finite periodic words and covering rates}
We identify words of length $p$ with their periodic extensions.
We first realize prescribed complex lines at the positive frequencies
of an observed word. We then count how many choices of these lines
can occur in one set of small diameter.

\begin{lemma}\label{lem:lines}
Let $p$ be an odd prime, $m\ge2$, $D=(p-1)/2$, $I_+=\{1,\ldots,D\}$ and
\[
 V=V_p^0=\left\{x\in(\R^m)^p:\sum_{t\in[p]}x_t=0\right\}
\]
with the sup norm. On complex vectors the sup norm uses the moduli
of the coordinates. Let $G:S(V)\to W$ be equivariant and continuous
for the cyclic shift, where $W$ is a complex representation of
$\mathbb Z_p$ of dimension $e<D$ with only nontrivial characters.
Then $A=G^{-1}(0)$ is nonempty.

Suppose $\norm{x}_2^2\ge\beta p$ for every $x\in A$ with $\beta>0$.
Put $\delta=\frac14\sqrt{\beta/m}$ and let $f\in C(A,\R^m)$ satisfy
$\sup_{x\in A}\norm{f(x)-x_0}_\infty\le\delta$.
For any $\lambda_k\in\C^{m-1}$ with $\norm{\lambda_k}_\infty\le1$
for $k\in I_+$, there is $x\in A$ such that $w=I_f^{[p]}(x)$ satisfies
\[
 \widehat w(k)=a_k(1,\lambda_k)\quad(k\in I_+),\qquad
 \#\{k\in I_+:|a_k|\le\delta\}\le e.
\]
\end{lemma}

\begin{proof}
Since $p$ is prime, every nonidentity element generates $\mathbb Z_p$.
The only shift-invariant word in $V$ is zero and $W$ has no trivial
character, so both sphere actions are free. As
$2e<2mD=\dim_\R V$, Lemma~\ref{lem:dold} applied to $G$ gives
$A\ne\varnothing$.

Fix the slopes $(\lambda_k)_{k\in I_+}$. By Tietze, extend $f$ continuously to
$\widetilde f:S(V)\to\R^m$. The word map $I_{\widetilde f}^{[p]}$
is automatically equivariant, and we need the perturbation bound
only on $A$. For $x\in S(V)$ put
$z_k=\widehat{I_{\widetilde f}^{[p]}(x)}(k)$ and $a_k=z_{k,1}$.
We have $mD$ complex dimensions available. The equations for $G$
use $e$, and prescribing the lines uses $(m-1)D$. We impose
$D-e-1$ further equations, leaving the target two real dimensions
below $V$. For this we use evaluations of polynomials of degree at
most $e$, since a nonzero such polynomial has at most $e$ roots.

Choose $1\le s_k<p$ with $ks_k\equiv1\pmod p$ and define
\[
 B(x)=\big((|a_k|-\delta)_+a_k^{s_k}\big)_{k\in I_+},\qquad
 \cP_e=\{(P(k))_{k\in I_+}:P\in\C[t],\ \deg P\le e\}.
\]
Consider the continuous map on $S(V)$ with components
\[
 G(x),\qquad
 \big((z_{k,2},\ldots,z_{k,m})-a_k\lambda_k\big)_{k\in I_+},
 \qquad B(x)+\cP_e\in\C^{I_+}/\cP_e.
\]
Write $\omega=e^{2\pi i/p}$. By Section~\ref{subsec:words} a shift
multiplies $z_k$ by $\omega^k$, so the second component has weights
$k\in I_+$. It multiplies $B(x)$ by $\omega$ since $ks_k\equiv1\pmod p$.
Thus the exponents $s_k$ give the same character at all frequencies.
This scalar action preserves $\cP_e$, making the map equivariant.
As $e<D$, evaluation on $I_+$ is injective on polynomials of degree at
most $e$. Thus $\dim_\C\cP_e=e+1$, and the target has real dimension
\[
 2\big[e+(m-1)D+D-e-1\big]=2mD-2=\dim_\R V-2.
\]
All target characters are nontrivial. Lemma~\ref{lem:dold} gives
a common zero $x\in A$. Since $A$ is invariant, $w=I_f^{[p]}(x)$
satisfies
\[
 \widehat w(k)=a_k(1,\lambda_k)\quad(k\in I_+),\qquad
 \norm{w-x}_\infty\le\delta.
\]

Let $\bar w$ be the constant word equal to the mean of $w$.
Since $4\delta\sqrt{pm}=\sqrt{\beta p}$ and $x\in V_p^0$,
Euclidean orthogonal projection onto $V_p^0$ gives
\[
 \norm{w-\bar w}_2\ge\norm{x}_2-\norm{w-x}_2
 \ge\sqrt{\beta p}-\delta\sqrt{pm}=3\delta\sqrt{pm}.
\]
If $B(x)=0$, then all $|a_k|\le\delta$. Parseval's identity,
conjugate symmetry and the line equations would give
\[
 \norm{w-\bar w}_2^2=2\sum_{k\in I_+}\norm{z_k}_2^2
 \le 2Dm\delta^2<pm\delta^2.
\]
Thus $B(x)\in\cP_e$ is the evaluation of a nonzero polynomial
of degree at most $e$. At most $e$ entries vanish, so
$|a_k|>\delta$ for at least $D-e$ indices.
\end{proof}

\begin{lemma}\label{lem:periodic-word-cover}
Under the hypotheses of Lemma~\ref{lem:lines}, let $L>1$, $0<\tau<1/L$ and
\[
 Q=\big(\lfloor(L\tau)^{-1}\rfloor+1\big)^{2(m-1)},
 \qquad \eta_L=\frac{2m}{(\delta L)^2}.
\]
Then
\begin{equation}\label{eq:periodic-word-packing}
 Q^D\le N(I_f^{[p]}(A),\norm\cdot_\infty,\tau)\,2^D Q^{e+\eta_Lp}.
\end{equation}
\end{lemma}

\begin{proof}

Starting at a corner of $[-1/2,1/2]+i[-1/2,1/2]$, take a grid of
spacing $L\tau$ with $\lfloor(L\tau)^{-1}\rfloor+1$ points in each
real direction. Its $(m-1)$-fold product gives $Q$ slopes of sup norm
at most one. By Lemma~\ref{lem:lines} choose one witness word for
each of the $Q^D$ arrays.
We count labelled pairs $(\lambda,w)$ since different arrays may give
the same word.

Take a minimizing cover of $I_f^{[p]}(A)$ of mesh less than $\tau$.
In each member containing a witness fix one pair $(\lambda,w)$.
If another pair $(\lambda',w')$ there has $\lambda'_k\ne\lambda_k$
at an index with $|a_k|>\delta$, then
\[
 \delta L\tau\le |a_k|\norm{\lambda_k-\lambda'_k}_\infty
 \le\sqrt2\,\norm{\widehat w(k)-\widehat w'(k)}_2.
\]
Indeed, write $a_k(\lambda_k-\lambda'_k)=a_k\lambda_k-a'_k\lambda'_k+
(a'_k-a_k)\lambda'_k$. In a coordinate attaining the sup norm on
the left, use $|\lambda'_{k,j}|\le1$ and Cauchy--Schwarz on the
first and $(j+1)$st Fourier components.
Let $J$ be the set of such indices. By Parseval,
\[
 |J|(\delta L\tau)^2
 \le 2\sum_{k\in J}\norm{\widehat w(k)-\widehat w'(k)}_2^2
 \le 2pm\tau^2.
\]
Thus $|J|\le\eta_Lp$. Including the at most $e$ exceptional
indices, the arrays differ at no more than $e+\eta_Lp$ positions.
Choosing these positions and their entries gives at most $2^D Q^{e+\eta_Lp}$ pairs in each
cover member. Counting all labels proves \eqref{eq:periodic-word-packing}.
\end{proof}

We now apply the estimate to $X=\overline{\bigcup_p K_p}$.
Let $F:X\to\R^m$ be the projection $F(x)=x_0$ and set
$\delta_*=\frac14\sqrt{\beta_1/m}$.

\begin{proposition}\label{prop:lower}
For every $f\in C(X,\R^m)$ with $\norm{f-F}_\infty\le\delta_*$,
\begin{equation}\label{eq:lower}
 \obsmd_\sigma(f)
 \ge (m-1)(1-2b).
\end{equation}
\end{proposition}

\begin{proof}
For each prime $p\ge17$, take $V=V_p^0$ and let $G$ list the
Fourier constraints in \eqref{eq:Kp} on $S(V)$. Its target has
nonzero weights $k$ and complex dimension
$e_p=\sum_{j\ge1}\lfloor p\beta_j\rfloor\le bp<D=(p-1)/2$.
The zero set $A_p=K_p\cap S(V)$ lies in $X$, and
Proposition~\ref{prop:averages} gives the energy bound with
$\beta=\beta_1$. Lemma~\ref{lem:periodic-word-cover} thus applies to
$f|_{A_p}$ with $e=e_p$ and $\delta=\delta_*$.

Fix $L>1$ and $0<\tau<1/L$. Then $Q$ is independent of $p$ and
$N_f(p,\tau)\ge N(I_f^{[p]}(A_p),\norm\cdot_\infty,\tau)$.
Take logarithms in \eqref{eq:periodic-word-packing}, divide by $p$
and let $p\to\infty$ through the primes. By Lemma~\ref{lem:rates}(i)
and $Q\ge(L\tau)^{-2(m-1)}$, for all sufficiently large $L$ we obtain
\[
 S_f(\tau)\ge\left(\tfrac12-b-\eta_L\right)\log Q-\tfrac12\log 2
 \ge(m-1)(1-2b-2\eta_L)\log\frac1{L\tau}-\tfrac12\log 2.
\]
Dividing by $\log(1/\tau)$, taking the lower limit as $\tau\to0$
and then letting $L\to\infty$ proves \eqref{eq:lower}.
\end{proof}

\begin{proof}[Proof of Proposition~\ref{prop:main-construction}]
Periodic points are dense by construction, and
Proposition~\ref{prop:averages} gives uniformity and $\mdim(X,\sigma)=0$.
Proposition~\ref{prop:lower} and the observation after
Lemma~\ref{lem:obstruction} give the lower bound and a pair
in a common fiber of $q$ with $\norm{x^-_0-x^+_0}_\infty\ge
2\delta_*=\frac12\sqrt{b/(2m)}$.
\end{proof}

\section{A subshift with no nontrivial finite-entropy factor}
\label{sec:attachment}

Let $(X,\sigma)$ be uniform with dense periodic points and distinct
$x^-,x^+$ identified by every finite-entropy factor map, as in
Proposition~\ref{prop:main-construction}. We use this single pair to
force every finite-entropy factor of a new subshift $Z$ to be trivial.

\subsection{Products of periodic sequences}
Choose $u\in C(X,[0,1])$ with $u(x^-)=0$ and $u(x^+)=1$. For each
integer $m\ge1$ define $L_m:X\to[0,1]^\Z$ by
\begin{equation}\label{eq:stretch}
 (L_m x)_{hm+\ell}
 =\left(1-\frac{\ell}{m}\right)u(\sigma^h x)
 +\frac{\ell}{m}u(\sigma^{h+1}x),
 \qquad h\in\Z,\quad \ell\in[m].
\end{equation}
Then $L_m$ is continuous, $\sigma^m\circ L_m=L_m\circ\sigma$, and
adjacent entries of $L_m x$ differ by at most $1/m$. Since
$(L_m x)_0=u(x)$, for every fixed $R\ge1$ we have
\[
 \max_{|t|\le R}|(L_m x)_t-u(x)|\le R/m.
\]

All products of sequences below are coordinatewise. Let $\mathcal W$
consist of the finite products
\begin{equation}\label{eq:products}
 w=s\prod_{\nu=1}^k b_\nu,\qquad
 b_\nu=\sigma^{r_\nu}L_{m_\nu}x_\nu,\qquad
 m_\nu=i_\nu!,\qquad 1\le i_1<\cdots<i_k,
\end{equation}
where $s\in[0,1]$, $r_\nu\in[m_\nu]$ and each $x_\nu$ is periodic
in $X$. We require that
\[
 \sigma^{m_\nu}\left(s\prod_{\ell<\nu} b_\ell\right)
 =s\prod_{\ell<\nu} b_\ell\qquad(1\le\nu\le k).
\]
The case $k=0$ gives all constant sequences. Every product is periodic
since $L_m$ sends a point of period $p$ to a point fixed by
$\sigma^{mp}$. Shifting a product preserves the period conditions.
A phase outside $[m_\nu]$ can be reduced modulo $m_\nu$ by shifting
$x_\nu$, so $\sigma\mathcal W=\mathcal W$. Thus
$Z=\overline{\mathcal W}$ is a nontrivial subshift with dense periodic
points. It is closed under multiplication by constants in $[0,1]$.

\begin{lemma}\label{lem:append}
Suppose $v\in\mathcal W$ has a representation using only scales
smaller than $m=i!$, and $\sigma^m v=v$. Then
$\Phi_{v,m}(x)=v\,L_m x$ maps $X$ continuously into $Z$ and
$\sigma^m\circ\Phi_{v,m}=\Phi_{v,m}\circ\sigma$.
\end{lemma}

\begin{proof}
For periodic $x$, appending $L_m x$ to the product is allowed by
\eqref{eq:products}. Density and continuity give the inclusion for
all $x$, and the identity follows from \eqref{eq:stretch}.
\end{proof}

\begin{lemma}\label{lem:constant-factor}
Every finite-entropy factor map of $(Z,\sigma)$ is constant.
\end{lemma}

\begin{proof}
Fix $w\in\mathcal W$ and a representation \eqref{eq:products}.
For all sufficiently large $j$, the integer $m=j!$ exceeds every
$m_\nu$ and is divisible by the period of $w$. Thus
$\Phi_m=\Phi_{w,m}$ of Lemma~\ref{lem:append} is defined for all such $m$.

Let $\pi:(Z,\sigma)\to(Y,S)$ be a factor map with $\htop(Y,S)<\infty$.
Then $\pi\circ\Phi_m$ is a factor map of $(X,\sigma)$ onto its image
under $S^m$, whose entropy is at most $m\htop(Y,S)$. By our assumption on the pair $x^-,x^+$,
\[
 \pi(w\,L_m x^-)=\pi(w\,L_m x^+).
\]
The window bound after \eqref{eq:stretch} and $0\le w_t\le1$ give
$wL_mx^-\to0^\Z$ and $wL_mx^+\to w$. Thus $\pi(w)=\pi(0^\Z)$
for every $w\in\mathcal W$, a dense set.
\end{proof}

\subsection{Mean dimension of the product construction}
We use the following block estimate twice. Suppose $\Phi:X\to Y$
is continuous with $\Phi T=S^m\Phi$ and put $g=(A_m^S f)\circ\Phi$
for $f\in C(Y,\R)$. For $L\ge m$, $q=\lfloor L/m\rfloor$ and $r\in[m]$,
\begin{equation}\label{eq:blocks-C}
 \norm{(A_L^S f)\circ S^r\circ\Phi-A_q^T g}_\infty
 \le\frac{2r+2(L-qm)}L\norm f_\infty
 \le\frac{4m}L\norm f_\infty.
\end{equation}
Indeed, grouping complete blocks gives $(A_{qm}^S f)\circ\Phi=A_q^T g$.
Removing the shift and the remainder gives the two error terms.

For $N_j=\lfloor\sqrt j\,j!\rfloor$ we have $j!/N_j\to0$ and
$N_j/(j+1)!\to0$. Thus the shorter factors contribute many complete
blocks while the longer ones vary little over the averaging interval.

\begin{lemma}\label{lem:product-averages}
For every $f\in C(Z,\R)$ and
$0<a<1$ we have
\[
 \lim_{j\to\infty}\norm{A_{\lfloor aN_j\rfloor}f-A_{N_j}f}_\infty=0.
\]
In particular, $\mdim(Z,\sigma)=0$.
\end{lemma}

\begin{proof}
Fix $f\in C(Z,\R)$, $0<a<1$ and write $N=N_j$. By density we may
estimate on $\mathcal W$. For every $\eps>0$ there are $R\ge1$
and $\delta>0$ such that two points differing by less than $\delta$
in each coordinate of $[-R,R]$ have $f$-values within $\eps$.

In a product $w$ as in \eqref{eq:products}, replace each $b_\nu$ with
$i_\nu>j$ by the constant sequence with value $(b_\nu)_0$. Denote the
resulting sequence by $y$. It belongs to $\mathcal W$, since the
constants can be absorbed into $s$. Since all entries lie in $[0,1]$,
telescoping the product and using \eqref{eq:stretch} gives
\[
 \max_{-R\le t\le N+R}|w_t-y_t|
 \le (N+R)\sum_{i>j}\frac1{i!}
 \le \frac{2(N+R)}{(j+1)!}=O(j^{-1/2}),
\]
so the replacement changes both averages by $o(1)$ uniformly in $w$.
If $y$ is constant its averages agree. Otherwise let $\sigma^r L_m x$
be the last remaining factor and $w_*$ the product of the preceding
ones including the multiplier. By construction $\sigma^m w_*=w_*$, so
\[
 y=\sigma^r(v\,L_m x),\qquad v=\sigma^{-r}w_*,\qquad
 \sigma^m v=v,\quad 0\le r<m\le j!.
\]

The shifted prefix $v$ still uses only scales smaller than $m$.
By Lemma~\ref{lem:append} we can apply \eqref{eq:blocks-C} with
$\Phi=\Phi_{v,m}$ and $g_{m,v}=(A_m^\sigma f)\circ\Phi_{v,m}$.

The family of all these $g_{m,v}$ is uniformly bounded and
equicontinuous. Indeed, for $\ell\in[m]$, \eqref{eq:stretch} gives
\[
 \max_{|t|\le R}|(\sigma^\ell(vL_m z))_t-(\sigma^\ell(vL_m z'))_t|
 \le\max_{-R\le h\le R+1}|u(\sigma^hz)-u(\sigma^hz')|.
\]
The right side is less than $\delta$ for sufficiently close $z,z'$,
uniformly in $m,v,\ell$. Our choice of $R,\delta$ then gives the
required estimate for $g_{m,v}$. By Arzel\`a--Ascoli the family admits
a finite $\eps$-net. Applying uniformity of $(X,\sigma)$ to the net
and using $\norm{A_n}_{\op}\le1$ gives
\[
 \lim_{n,n'\to\infty}\sup_{m,v}\norm{A_n g_{m,v}-A_{n'}g_{m,v}}_\infty=0.
\]
For $L=N_j$ and $L=\lfloor aN_j\rfloor$, we have $L/m\ge
\lfloor aN_j\rfloor/j!\to\infty$ uniformly in $m\le j!$.
Hence \eqref{eq:blocks-C} gives \eqref{eq:prefix} uniformly over
$\mathcal W$, and Lemma~\ref{lem:uniform} applies.
\end{proof}

\subsection{Consequences for factors}

\begin{proposition}\label{prop:product-factors}
For every input $(X,\sigma),x^-,x^+,u$ as above, the subshift
$Z=\overline{\mathcal W}$ has dense periodic points and contains
$L_1(X)=\{(u(\sigma^j x))_{j\in\Z}:x\in X\}$. Every factor
has zero mean dimension, and every nontrivial factor $(Y,S)$ satisfies
$\htop(Y,S)=\infty$ and $\mathrm{mdim}_{\mathrm{M}}(Y,S)>0$. Moreover, $Z$ has a
nontrivial factor nonhomeomorphic to $Z$.
\end{proposition}

\begin{proof}
Periodic points are dense by construction. Apply Lemma~\ref{lem:append}
with $v=1^\Z$ and $m=1$ to obtain $L_1(X)\subseteq Z$.
Lemmas~\ref{lem:product-averages} and~\ref{lem:uniform} give
zero mean dimension on all factors. 
Lemma~\ref{lem:constant-factor} and Corollary~\ref{cor:infinite-entropy-factors}
give the claims about entropy and $\mathrm{mdim}_{\mathrm{M}}(Y,S)$.

Let $I$ be the interval of constant sequences in $Z$ and put
$E=\{0^\Z,1^\Z\}$. Collapsing the two fixed points in $E$ to a
single point gives a factor $Z/E$. The homotopy $(z,s)\mapsto(1-s)z$
contracts $Z$ to $0^\Z$. The retraction $z\mapsto(z_0)_{t\in\Z}$ of
$Z$ onto $I$ fixes $E$ pointwise and hence induces a retraction of
$Z/E$ onto $I/E\cong S^1$. Thus $Z/E$ is nontrivial and
noncontractible, so it cannot be homeomorphic to $Z$.
\end{proof}

\subsection{A sharp bound for the subshift of \texorpdfstring{$[0,1]^\Z$}{[0,1]-valued sequences}}
We now choose the input so that $\mathrm{mdim}_{\mathrm{M}}(Z,\sigma)$ attains the largest
possible value for a subshift of $[0,1]^\Z$. We first record a sampling
estimate.

\begin{lemma}\label{lem:sampling}
Let $(X,T)$ and $(Y,S)$ be dynamical systems and $q\ge1$ an integer.
Suppose that a continuous embedding $\iota:X\hookrightarrow Y$ satisfies
$\iota\circ T=S^q\circ\iota$. For $d\in\cD(Y)$ put $d_X=\iota^*d$.
Then, with Bowen metrics taken for $T$ and $S$, respectively,
\[
 N(X,(d_X)_n,\eps)\le N(Y,d_{qn},\eps)
 \qquad(n\ge1,\ \eps>0).
\]
Consequently,
\[
 \lowmd(Y,S,d)\ge\frac1q\lowmd(X,T,d_X),\qquad
 \mathrm{mdim}_{\mathrm{M}}(Y,S)\ge\frac1q\mathrm{mdim}_{\mathrm{M}}(X,T).
\]
\end{lemma}

\begin{proof}
Since $(d_X)_n\le\iota^*d_{qn}$, pulling back a Bowen cover gives
the covering inequality. Taking logarithms, dividing by $n$ and
passing to the limit gives $S_{d_X}(\eps)\le qS_d(\eps)$.
Take lower exponents and then the infimum over $d\in\cD(Y)$,
using compatibility of $d_X$.
\end{proof}

\begin{proof}[Proof of Theorem~\ref{thm:counterexample}]
For each $m\ge4$ let $X_m$ be the subshift of
Section~\ref{sec:periodic} with $b=m^{-2}$. Write
$x_j=(x_{j,i})_{i\in[m]}$ and define an embedding
$\iota_m:X_m\to[0,1]^\Z$ by
\[
 (\iota_m x)_{mj+i}=2^{-m-1}(1+x_{j,i})
 \qquad(j\in\Z,\ i\in[m]).
\]
Then $\sigma^m\iota_m=\iota_m\sigma$. Set
\[
 U_m=\bigcup_{r\in[m]}\sigma^r\iota_m X_m,\qquad
 U=\{0^\Z\}\cup\bigcup_{m\ge4}U_m.
\]
Each $U_m$ is compact and shift invariant with dense periodic
points. Since $U_m\subset[0,2^{-m}]^\Z$, these sets converge to
$\{0^\Z\}$, so $U$ is compact with dense periodic points.

For $f\in C(U,\R)$ apply \eqref{eq:blocks-C} to $\Phi=\iota_m$.
Uniformity of $X_m$ gives uniform convergence of the averages on
each phase $\sigma^r\iota_m X_m$, hence on $U_m$. On the tail,
\[
 \sup_{N\ge1}\sup_{z\in U_m}|A_N f(z)-f(0^\Z)|
 \le\sup_{z\in U_m}|f(z)-f(0^\Z)|\longrightarrow0.
\]
Thus the averages are uniformly Cauchy on $U$.

Take the disjoint union $X_3\sqcup U$ as input, where $X_3$ is the
system of Proposition~\ref{prop:main-construction} for $m=3$, $b=1/16$.
Choose $u$ on $X_3$ as above and set $u(z)=z_0$ on $U$. This input
is uniform with dense periodic points. Any finite-entropy factor map
restricts on $X_3$ to a finite-entropy factor map onto its image, so it
identifies $x^-$ and $x^+$. Apply Proposition~\ref{prop:product-factors}
to this input and denote the resulting subshift by $Z$. The constant
points $0^\Z,1^\Z$ in $Z$ give the required pair by
Lemma~\ref{lem:constant-factor}. It remains to prove the sharp bounds.
Since $L_1|_U$ is the identity, Proposition~\ref{prop:product-factors}
gives $U\subseteq Z$.

For each $m\ge4$, apply Lemma~\ref{lem:sampling} to
$\iota_m:X_m\hookrightarrow Z$ with $q=m$.
Proposition~\ref{prop:main-construction} gives
\[
 \mathrm{mdim}_{\mathrm{M}}(Z,\sigma)\ge\frac1m\mathrm{mdim}_{\mathrm{M}}(X_m,\sigma)
 \ge\frac{m-1}{m}\left(1-\frac{2}{m^2}\right).
\]
Letting $m\to\infty$ gives $\mathrm{mdim}_{\mathrm{M}}(Z,\sigma)\ge1$.

Conversely, take $d(z,z')=\frac13\sum_{j\in\Z}2^{-|j|}|z_j-z'_j|$.
For $f(z)=z_0$, covering $[0,1]$ by at most $C/\tau$ open intervals
of length less than $\tau$ gives $S_f(\tau)\le\log(C/\tau)$ for
$0<\tau<1$. As $Y_f=Z$, \eqref{eq:word-entropy} gives
$S_d(2\tau)\le S_f(\tau)$. Consequently,
\[
 1\le\mathrm{mdim}_{\mathrm{M}}(Z,\sigma)\le\lowmd(Z,\sigma,d)
 \le\upmd(Z,\sigma,d)\le1.
\]
Thus $\mathrm{mdim}_{\mathrm{M}}(Z,\sigma)=1$, and this metric realizes both minima.
\end{proof}

\subsection{Applications}\label{subsec:applications}
The next consequence addresses the marker property case discussed
after \cite[Conjecture~3.3]{JQ}.

\begin{corollary}\label{cor:marker}
There exists a system with the marker property for which every
nontrivial factor has infinite entropy and some nontrivial factor
has zero mean dimension.
\end{corollary}

\begin{proof}
Let $(M,R)$ be an infinite minimal system with no nontrivial
finite-entropy factor, as constructed by Lindenstrauss~\cite{Lin95}.
Take the product with $(Z,\sigma)$ from Theorem~\ref{thm:counterexample}.
For every $n\ge1$ a point of $M$ has a neighborhood $V$ disjoint
from $R^jV$ for $1\le j\le n$, since $M$ has no periodic points.
All translates of $V$ cover $M$ by minimality. Thus $V\times Z$
is a marker for the product, which projects onto $Z$.

Let $\pi:M\times Z\to(Y,S)$ be a finite-entropy factor map. For a
periodic point $z\in Z$ of period $p$, the map $x\mapsto\pi(x,z)$
is a factor map of $(M,R^p)$ onto its image in $(Y,S^p)$, which has
entropy at most $p\htop(Y,S)$. By Lemma~\ref{lem:lift}, any pair it
separates would be separated by a finite-entropy factor of $(M,R)$.
Thus it is constant. By density of periodic points, $\pi(x,z)$ is
independent of $x$ for every $z\in Z$.
Thus $\pi$ factors through $Z$ and is constant by Theorem~\ref{thm:counterexample}.
Thus every nontrivial factor has infinite entropy, while $Z$ has
zero mean dimension. The product itself has positive $\mathrm{mdim}_{\mathrm{M}}(M\times Z,R\times\sigma)$ by
Corollary~\ref{cor:infinite-entropy-factors}, hence positive mean
dimension by the marker property and~\cite[Theorem~3.12]{LT}.
\end{proof}

For a system $X$ of infinite entropy, Corollary~\ref{cor:finite-spectrum}
applied to the point factor gives the factor entropy spectrum
\[
 [0,\Hfin(X)]\cup\{\infty\}.
\]
The example below shows that even the full spectrum $[0,\infty]$
does not guarantee separation of points by finite-entropy factors.

\begin{example}\label{ex:separation-essential}
There are systems of positive entropy with ordinary entropy
interpolation but without the small-entropy separation property.
There are also systems with factors of arbitrarily small positive
entropy but without ordinary entropy interpolation.
\end{example}

\begin{proof}
Let $Z$ be the system of Theorem~\ref{thm:counterexample}. Then $\htop(Z)=\infty$
and every finite-entropy factor of $Z$ is a singleton. For any system
$V$ let $X_V=Z\sqcup V$ be the disjoint union with both components
invariant. We claim that
\begin{equation}\label{eq:disjoint-union-finite-entropy}
 \htop(X_V)=\infty,\qquad \Hfin(X_V)=\Hfin(V).
\end{equation}
The first equality follows from the inclusion of $Z$. Any finite-entropy
factor map on $X_V$ is constant on $Z$. Its image is therefore the
union of a factor of $V$ and a fixed point, with entropy equal to
that of the former. Conversely, every finite-entropy factor of $V$
extends over $Z$ by adding a fixed point. This proves
\eqref{eq:disjoint-union-finite-entropy}. No such $X_V$ has
small-entropy separation.

Every $H\in[0,\infty]$ occurs as $\Hfin(X_V)$. For finite $H$, take
$V$ of entropy $H$ by applying Corollary~\ref{cor:intermediate}(i)
to a full shift on a sufficiently large finite alphabet over the point
factor. For $H=\infty$ take the countable product of binary full shifts,
whose finite projections have unbounded entropy.

By Proposition~\ref{prop:interpolation-hfin}, $H=\infty$ gives
ordinary interpolation, whereas $H=\log2$ gives factors of arbitrarily
small positive entropy but no ordinary interpolation.
\end{proof}

Among systems $(X,T)$ of positive entropy, $\mathrm{mdim}_{\mathrm{M}}(X,T)=0$ implies ordinary
interpolation, which in turn implies the existence of factors of
arbitrarily small positive entropy. Both implications are strict.

\section{Optimal metrics}\label{sec:optimal}

\subsection{Two choices of scale}
Fix $(X,T)$ and put $a=\sup_{m\ge1}a_m(X,T)$, with $a_m(X,T)$
defined by \eqref{eq:observable-value}.
Lemma~\ref{lem:approx}(i) gives $a\le\mathrm{mdim}_{\mathrm{M}}(X,T)$. If $a=\infty$,
both metric mean dimensions are infinite for every compatible metric.
For $a<\infty$ we construct a compatible metric $d_*$ with
$\upmd(X,T,d_*)\le a$. The construction also gives $a=\mathrm{mdim}_{\mathrm{M}}(X,T)$.

For every $b>a$, each ball contains some $u$ with $\obsmd_T(u)<b$.
Lemma~\ref{lem:approx}(ii) then gives arbitrarily small radii $r$
at which orbit words have efficient covers. Only one such radius is
needed at each stage; no prescribed decay rate is required. For the final
metric, fix the branching numbers $B_i$ in advance and set
\[
 \rho_k=2/P_k^*,\qquad P_k^*=\prod_{i=1}^k B_i.
\]
Lemma~\ref{lem:compression} turns the number of children into an
oscillation bound independent of their widths. With $B_i=2^i$, the
numbers $s_k=\log P_k^*$ satisfy $s_k/s_{k-1}\to1$. Hence the bound at
$\rho_k$ controls the normalized covering rate throughout
$[\rho_k,\rho_{k-1})$ with a multiplicative loss tending to one.

We use the maximum of the absolute scalar entries as the word norm
$\norm\cdot_\infty$. Euclidean norms $\norm\cdot_2$ are unnormalized.

\subsection{A perturbation estimate}
For an interval partition $\cP_j$ as in Section~\ref{subsec:names},
number the cells from left to right starting at zero, and let $\ell_j$
be the cell-number function. Write $\ell=(\ell_1,\ldots,\ell_m)$.
The name of $f\in C(X,\R^m)$ at time $t$ is $\ell(f(T^tx))$.

\begin{proposition}\label{prop:joint-perturbation}
Let $\mathcal B\subset C(X,\R^m)$ be a nonempty open ball, let
$\cP_1,\ldots,\cP_m$ be interval partitions and let
$R_1,\ldots,R_m\subset\R$ be nonempty finite sets. Fix $p>a$ and
$0<\gamma<1/4$. For arbitrarily large $n$, with $L=\lfloor\gamma n\rfloor$,
there are $s>0$ and a nonempty open ball $\mathcal B'$ of arbitrarily
small radius with $\overline{\mathcal B'}\subset\mathcal B$ such
that the following holds.

For each $x\in X$ there is a partition of $[n]$ into single positions
forming a set $G$, designated intervals of length $L$ and a terminal
interval of length less than $2L$. The partition and the references
below are fixed for $x$ independently of $f\in\overline{\mathcal B'}$.
For every such $f$,
\begin{equation}\label{eq:joint-hits}
 \#\{(t,j):t\in G,\ 1\le j\le m,\ \dist(f_j(T^tx),R_j)\le s\}\le pn.
\end{equation}
Each designated interval starting at $t$ has reference $*$ or an
earlier time $t'$ with $0\le t'<t$. Fix $t$, a reference and a
length-$t$ prefix of the name in the given partitions. Among all
$(x,f)$ with this prefix for which a designated interval starts at
$t$ with this reference, the total number of distinct names on the
interval is at most
\begin{equation}\label{eq:joint-names}
 \exp\big((4+m\log 7)L\big).
\end{equation}
There is no such restriction on the terminal interval.
\end{proposition}

We decode similar windows from the preceding labels. For the other
windows we use separation of their row vectors and a uniform operator
bound to control the covariance of a Gaussian perturbation. Each
specified scalar position contributes one power of the radius in
the probability estimate. A uniform modulus of continuity then
transfers the estimates at finitely many centers to all orbit words.

Constants in this subsection and the next may
depend on the fixed data of the proposition, but are independent of
$n$ and the covering radius. Choose $a<b<q<p$. If $u_0$ is the center
of $\mathcal B$, choose $\xi>0$ such that $\overline B(u_0,4\xi)\subset\mathcal B$
and distinct cuts of each partition are more than $8\xi$ apart.
By \eqref{eq:observable-value}, choose $u\in B(u_0,\xi)$ with
$\obsmd_T(u)<b$. We defer the choice of radius in
Lemma~\ref{lem:approx}(ii) until the window parameters are fixed.

\medskip
\noindent\emph{Continuous labels.}
For each cut $c$ let $\chi_c$ be zero on $(-\infty,c-\xi]$, one on
$[c+\xi,\infty)$ and affine in between. Let $Q_j$ be the sum of the
$\chi_c$ over the cuts of $\cP_j$. The map
$Q(v)=(Q_j(v_j))_{j=1}^m$ is bounded and Lipschitz, and
\begin{equation}\label{eq:soft-labels}
 \norm{v-v'}_\infty\le2\xi
 \quad\Longrightarrow\quad \norm{Q(v)-\ell(v')}_\infty\le1.
\end{equation}
Indeed, only a cut within $3\xi$ of $v_j$ can contribute an error in
coordinate $j$, and there is at most one such cut. This estimate
does not require the partition intervals to have comparable lengths.

\medskip
\noindent\emph{Window vectors.}
Choose $M\ge1$ with $\norm{Q(v)}_2\le M$ for all $v\in\R^m$.
For $y=(y_i)_{i\in[n]}\in(\R^m)^n$ put $Y_i=Q(y_i)$.
Take $A>1$ and $0<\eta,\alpha<1$, to be fixed below, and set
$h=\lfloor\eta L\rfloor\ge1$ for large $n$. For $0\le t\le n-L$
define
\[
 a_t(k)=\frac1L\sum_{i\in[L]}Y_{t+i}e^{-2\pi\mathrm i ki/L},
 \qquad z_t(k)=\operatorname{proj}_{\overline B(0,A/\sqrt L)}a_t(k)
 \qquad(k\in[L]).
\]
We project onto the closed Euclidean ball in $\C^m$. In the unitary
normalization of Section~\ref{subsec:words},
$a_t=L^{-1/2}\widehat{(Y_{t+i})_{i\in[L]}}$.
With $(D_jv)(k)=e^{2\pi\mathrm i kj/L}v(k)$ put
\begin{equation}\label{eq:window-vector}
 w_t(y)=\frac1h\sum_{j\in[h]}D_{-j}z_{t+j},
 \qquad t\in I:=\{0,\ldots,n-2L\}.
\end{equation}
We identify complex vectors with real vectors by separating their
real and imaginary parts. Each $w_t$ is the same continuous function
of the word starting at $t$, using at most $2L$ positions.

\begin{lemma}\label{lem:window-matrix}
For $t\in I$,
\[
 \norm{w_t}_2\le M,\qquad
 \norm{w_t-z_t}_2\le2M\sqrt\eta,\qquad
 \norm{w_t(y)-w_t(y')}_2\le C\norm{y-y'}_\infty.
\]
The real matrix $W(y)$ with rows $w_t(y)$ satisfies
\begin{equation}\label{eq:window-operator}
 \norm{W(y)}_{\op}\le A\sqrt{(n+h)/h}\le C.
\end{equation}
\end{lemma}

\begin{proof}
Parseval gives $\norm{a_t}_2^2=L^{-1}\sum_{i\in[L]}\norm{Y_{t+i}}_2^2$.
Projection is nonexpansive and commutes with $D_j$. The window starting
at $t+j$ differs from the cyclic left translate of the window at $t$
in at most $j$ entries. Hence for $j\in[h]$,
\[
 \norm{D_{-j}z_{t+j}-z_t}_2
 \le\norm{D_{-j}a_{t+j}-a_t}_2\le2M\sqrt{j/L}.
\]
Averaging proves the first two bounds. The Lipschitz estimate follows
from Parseval, nonexpansiveness and the Lipschitz bound for $Q$.

For real coefficients $c_t$ group the terms of $\sum_t c_tw_t$ by
$v=t+j$. Put $J_v=\{t\in I:0\le v-t<h\}$. The cutoff and discrete
orthogonality give
\[
 \norm{\sum_{t\in J_v}c_tD_{t-v}z_v}_2^2
 \le\frac{A^2}L\sum_{k\in[L]}
 \left|\sum_{t\in J_v}c_te^{2\pi\mathrm i kt/L}\right|^2
 =A^2\sum_{t\in J_v}c_t^2,
\]
since the indices in $J_v$ have distinct residues modulo $L$. Summing
the square roots and using Cauchy--Schwarz, we get
\[
 \norm{\sum_{t\in I}c_tw_t}_2
 \le\frac Ah\sqrt{(n+h)\sum_v\sum_{t\in J_v}c_t^2}
 =A\sqrt{\frac{n+h}h}\,\norm c_2.
\]
Here each $t$ belongs to $h$ such sets. Since $h/n\to\eta\gamma>0$,
this proves \eqref{eq:window-operator}.
\end{proof}

Call $t\in I$ \emph{predictable} if $\norm{w_t}_2<\alpha$ or
$\norm{w_t-w_{t'}}_2<\alpha$ for some $0\le t'<t$. In the first case
use the artificial reference $*$, setting $a_*=z_*=w_*=0$ and using
the zero vector for both the continuous and the discrete reference
labels at every position. Otherwise use the earliest witnessing $t'$.

\begin{lemma}\label{lem:predictable}
One can fix $A,\eta,\alpha$ independently of $n$ so that
\eqref{eq:joint-names} holds at every predictable time of
$y=I_u^{[n]}(x)$, jointly over $x$ and all $f$ with $\norm{f-u}_\infty\le2\xi$.
\end{lemma}

\begin{proof}
Put $P=\prod_{j=1}^m|\cP_j|$. Choose $0<\beta<1/4$ and then $A$ so that
\[
 4\beta^2\log P\le1,\qquad
 \frac{4mM^2}{A^2}\log(1+4M/\beta)\le1.
\]
Choose $\eta,\alpha$ with $\alpha+4M\sqrt\eta\le\beta$.
Lemma~\ref{lem:window-matrix} gives $\norm{z_t-z_{t'}}_2\le\beta$,
also for $t'=*$. Let $J$ be the union of the frequencies at which
either window was clipped. By Parseval,
\[
 |J|\le 2M^2L/A^2,\qquad \norm{(a_t-a_{t'})|_{J^c}}_2\le\beta.
\]
The window difference has unitary transform $\sqrt L(a_t-a_{t'})$
and norm at most $2M\sqrt L$. Apply \eqref{eq:templates} with
radius parameter $2M$, error parameter $\beta$ and
$r=2M^2L/A^2$. There are at most $2^L$ supports and
$(1+4M/\beta)^{2mr}\le e^L$. Thus a common list of at most
$2^Le^L$ templates contains a $v$ with
\begin{equation}\label{eq:predict-template}
 \sum_{i\in[L]}\norm{Y_{t+i}-Y_{t'+i}-v_i}_2^2\le4\beta^2L,
\end{equation}
where we omit $Y_{t'+i}$ for $t'=*$.

At most $4\beta^2L$ times have error greater than one in
\eqref{eq:predict-template}. Recording their locations and full labels
costs at most $2^LP^{4\beta^2L}\le2^Le^L$ choices. At every other
time, \eqref{eq:soft-labels} at the two windows shows that the label
at $t+i$ differs from the reference label plus $v_i$ by at most
three in each coordinate. The two label errors contribute at most
one each, and the template error contributes at most one. Each
integer label therefore has at most seven choices.
Decode in increasing order of $i$. Since $t'+i<t+i$ for an earlier
reference, its label is already known even when the windows overlap.
Using the decoded label at each step prevents accumulation of errors.
Multiplying the bounds gives $2^{2L}e^{2L}7^{mL}\le\exp((4+m\log7)L)$.
\end{proof}

\subsection{Gaussian perturbations}
Fix the parameters of Lemma~\ref{lem:predictable} and a cube
$[-D,D]^{mn}$ containing $I_u^{[n]}(X)$, with $D$ independent of $n$.
For an integer $\nu\ge1$ put
\[
 e(w)=\frac{(1,w)}{\sqrt{1+\norm w_2^2}},\qquad
 F(w)=w\otimes w\otimes e(w)^{\otimes\nu}.
\]
Take independent standard Gaussian vectors $g_1,\ldots,g_m$ in the
real Euclidean tensor space containing $F(w)$, and define
\[
 Z_{t,j}(y)=\langle g_j,F(w_t(y))\rangle
 \qquad(t\in I,\ 1\le j\le m).
\]
For each output coordinate we use the same $g_j$ at every time.

\begin{lemma}\label{lem:joint-small-ball}
There is a choice of $\nu$, independent of $n$, with the following
property. Suppose $S\subseteq I$ satisfies
\[
 \norm{w_t(y)}_2\ge\alpha/2\quad(t\in S),\qquad
 \norm{w_t(y)-w_{t'}(y)}_2\ge\alpha/2\quad(t\ne t',\ t,t'\in S).
\]
For any set $J$ of $l$ distinct scalar positions $(t,j)$ with $t\in S$,
any $v\in\R^J$ and any $r>0$,
\[
 \Prob\{\norm{Z_J(y)-v}_\infty\le r\}\le(Cr)^l.
\]
\end{lemma}

\begin{proof}
For $\norm w_2,\norm{w'}_2\le M$,
\[
 1-\langle e(w),e(w')\rangle^2
 =\frac{\norm{w-w'}_2^2+\norm w_2^2\norm{w'}_2^2-\langle w,w'\rangle^2}
 {(1+\norm w_2^2)(1+\norm{w'}_2^2)}
 \ge\frac{\norm{w-w'}_2^2}{(1+M^2)^2}.
\]
Thus the normalized vectors at distinct times of $S$ have inner
products of modulus at most some fixed $\rho<1$. For one output
coordinate the covariance at $t,t'$ is
$\langle w_t,w_{t'}\rangle^2\langle e(w_t),e(w_{t'})\rangle^\nu$.
On $S$ its diagonal is at least $(\alpha/2)^4$, while the sum of
absolute off-diagonal entries in a row is at most
\[
 \rho^\nu\sum_{t'\in I}\langle w_t,w_{t'}\rangle^2
 \le\rho^\nu\norm{W(y)}_{\op}^2 M^2.
\]
By \eqref{eq:window-operator}, one $\nu$ independent of $n,y,S$
makes this at most $(\alpha/2)^4/2$. Entries at different times for
one coordinate may be correlated. Diagonal dominance nevertheless
bounds every principal submatrix below by $(\alpha/2)^4/2$ times the
identity. Independence across output coordinates gives the same
bound for $Z_J$, even if several positions have the same time.
Its density is bounded by $C_0^l$.
Integrating over the cube of side $2r$ proves the claim.
\end{proof}

\begin{lemma}\label{lem:uniform-gaussian}
For each $0<\theta<1$ there is $C_\theta$ independent of $n$ such that,
with probability at least $3/4$,
\begin{equation}\label{eq:uniform-gaussian}
 \sup_y\norm{Z(y)}_2\le C_\theta\sqrt n,\qquad
 \norm{Z(y)-Z(y')}_2\le C_\theta\sqrt n\,\norm{y-y'}_\infty^\theta
 \quad\text{for all }y,y'.
\end{equation}
The inputs range over the cube $[-D,D]^{mn}$ and the Euclidean norm
includes all $t\in I$ and all output coordinates.
\end{lemma}

\begin{proof}
If two matrices have rows $a_t$ and $b_t$, the matrix with rows
$a_t\otimes b_t$ has operator norm at most
$\norm{(a_t)_t}_{\op}\max_t\norm{b_t}_2$. Indeed, writing the input
tensor in slices $v_i$ along the second factor gives
\[
 \sum_t\left|\sum_i b_{t,i}\langle a_t,v_i\rangle\right|^2
 \le\max_t\norm{b_t}_2^2\sum_i\sum_t|\langle a_t,v_i\rangle|^2
 \le\max_t\norm{b_t}_2^2\,\norm{(a_t)_t}_{\op}^2\sum_i\norm{v_i}_2^2.
\]
For the matrix $U(y)$ with rows $F(w_t(y))$, this bound and
Lemma~\ref{lem:window-matrix} yield
\begin{equation}\label{eq:tensor-operator}
 \norm{U(y)}_{\op}\le C,\qquad
 \norm{U(y)-U(y')}_{\op}\le C\norm{y-y'}_\infty.
\end{equation}
For the second inequality, telescope the tensor product. Each term
retains one unchanged $w$ factor, evaluated throughout at $y$ or at
$y'$, to which \eqref{eq:window-operator} applies. The difference
factor has row norms at most $C\norm{y-y'}_\infty$ since $e$ is
Lipschitz on the ball of radius $M$. The other row norms are uniformly
bounded. This explains the two unnormalized factors in $F$.

For fixed $y,y'$ at distance at most $r$, the covariance of
$Z(y)-Z(y')$ has operator norm at most $C^2r^2$ by
\eqref{eq:tensor-operator} and independence. There are at most $mn$
output eigenvalues, regardless of the dimension of the tensor space.
Diagonalizing and using
$\E\exp(g^2/4)=\sqrt2$ for a standard scalar Gaussian $g$ gives
\begin{equation}\label{eq:gaussian-net-tail}
 \Prob\{\norm{Z(y)-Z(y')}_2>Br\sqrt n\}
 \le 2^{mn/2}\exp(-B^2n/(4C^2)).
\end{equation}
The same bound holds for $\norm{Z(y)}_2$ with $r=1$.

For $j\ge0$ take a sup-norm $2^{-j}$-net $E_j$ of the input cube of
size at most $\exp(C_1n(j+1))$. Apply \eqref{eq:gaussian-net-tail}
to all pairs in $E_j\cup E_{j+1}$ at distance at most $4\cdot2^{-j}$,
with $r=4\cdot2^{-j}$ and $B=B_0\sqrt{j+1}$. Also bound $\norm{Z(y)}_2$
at all points of $E_0$ using $B=B_0$. At level $j$ there are at most
$\exp(C_2n(j+1))$ tests. Taking $B_0$ sufficiently large makes the
total failure probability at most $\sum_{j\ge0}e^{-3n(j+1)}<1/4$.

On this event approximate each input by successive net points.
If $\norm{y-y'}_\infty\le2^{-j}$, compare their approximants in
$E_j$ and sum the increments on both chains. Continuity for fixed $n$
gives
\[
 \norm{Z(y)-Z(y')}_2
 \le C_3\sqrt n\sum_{i\ge j}2^{-i}\sqrt{i+1}
 \le C_4\sqrt n\,2^{-j}\sqrt{j+1}.
\]
Starting from $E_0$ also bounds $\sup_y\norm{Z(y)}_2$. Since
$2^{-j}\sqrt{j+1}=O_\theta(2^{-\theta j})$, choosing $j$ with
$2^{-j-1}<\norm{y-y'}_\infty\le2^{-j}$ proves the claimed modulus
for distances up to one. For larger distances use the supremum bound.
\end{proof}

\begin{proof}[Proof of Proposition~\ref{prop:joint-perturbation}]
Choose $0<\theta<1$ with $\theta q>b$. Put $\delta=(p-q)/4$, choose
$K_1,K_2\ge1$ with $C_\theta^2/K_i^2\le\delta$ and set $\lambda=\xi/K_1$.
On the event in Lemma~\ref{lem:uniform-gaussian}, at most $\delta n$
scalar positions of $Z(y)$ exceed $K_1$ in absolute value. Whenever
$\norm{y-y'}_\infty<r$, at most $\delta n$ scalar positions of
$Z(y)-Z(y')$ exceed $K_2r^\theta$ in absolute value.

All window and tensor parameters are now fixed independently of $n$
and $r$. Choose $r_0<1$ small enough for the estimates below and use
\eqref{eq:equal-radius} for the previously chosen $u$ to obtain a
single $r<r_0$ and covers for all sufficiently large $n$. At a center
$y^i$ consider every set $J$ of $\lceil qn\rceil$ scalar positions
whose set of distinct times satisfies Lemma~\ref{lem:joint-small-ball}
at $y^i$. We need all such $J$ because the scan of a nearby word
can select times missed by the scan of $y^i$. Exclude the event
\begin{equation}\label{eq:center-event}
 \dist\big(y^i_{t,j}+\lambda Z_{t,j}(y^i),R_j\big)\le D_0r^\theta
 \quad((t,j)\in J),\qquad D_0=2+\lambda K_2.
\end{equation}
If no such $J$ exists, there is no event to exclude. There are at most
$2^{mn}$ choices of positions and at most $(\max_j|R_j|)^{mn}$
assignments of targets. For each assignment the small-ball radius
for $Z_J$ is $D_0r^\theta/\lambda$. Thus
Lemma~\ref{lem:joint-small-ball} bounds the failure probability at one
center by $C_5^n r^{\theta qn}$. The union bound over the centers gives
\[
 NC_5^nr^{\theta qn}\le(C_5r^{\theta q-b})^n<2^{-n}
\]
provided $r_0$ was chosen sufficiently small. For all large $n$ there
is a choice of $g_1,\ldots,g_m$ satisfying \eqref{eq:uniform-gaussian}
and excluding \eqref{eq:center-event} at every center.

Write $[z]_B=\max\{-B,\min\{z,B\}\}$ and define
\[
 v_j(x)=u_j(x)+\lambda[Z_{0,j}(I_u^{[n]}(x))]_{K_1}.
\]
Then $v$ is continuous and $\norm{v-u}_\infty\le\xi$.
For $t\in I$, the last position used in \eqref{eq:window-vector} is
$t+h+L-2<n$. Using the same $g_j$ at every time therefore gives
\begin{equation}\label{eq:local-gaussian}
 v_j(T^tx)=y_{t,j}+\lambda[Z_{t,j}(y)]_{K_1},
 \qquad y=I_u^{[n]}(x),\quad t\in I.
\end{equation}
Choose $0<s<\min\{\xi,r/2\}$ and an arbitrarily small ball
$\mathcal B'$ about $v$ of radius less than $s$.
Then $\overline{\mathcal B'}\subset\mathcal B$ and
$\norm{f-u}_\infty\le2\xi$ on this closed ball.

Scan $y$ from time zero. While at least $2L$ positions remain, take a
designated interval of length $L$ and advance by $L$ if the current
time is predictable. Otherwise add that time to $G$ and advance by
one. The remaining suffix has length less than $2L$.
Lemma~\ref{lem:predictable} gives \eqref{eq:joint-names}.
The vectors $w_t(y)$ for $t\in G$ have norms and pairwise distances
at least $\alpha$. Choose a center $y^i$ with $\norm{y-y^i}_\infty<r$.
By Lemma~\ref{lem:window-matrix}, taking $2Cr_0\le\alpha/2$ in
advance ensures norms and pairwise distances at least $\alpha/2$ at
$y^i$ for these same times.

If \eqref{eq:joint-hits} failed for some $f\in\overline{\mathcal B'}$,
discard the two exceptional sets of scalar positions for $Z(y)$ and
$Z(y)-Z(y^i)$ described above. More than $(p-2\delta)n>qn$ hits
remain. At each of them clipping is inactive, so \eqref{eq:local-gaussian}
and $\norm{f-v}_\infty<s$ give
\[
 \dist\big(y^i_{t,j}+\lambda Z_{t,j}(y^i),R_j\big)
 \le2s+r+\lambda K_2r^\theta\le D_0r^\theta.
\]
Selecting $\lceil qn\rceil$ of these positions contradicts the exclusion
of \eqref{eq:center-event}. This proves \eqref{eq:joint-hits}.
\end{proof}

\subsection{Refinement and joint counting}
We now apply Proposition~\ref{prop:joint-perturbation} at successive
resolutions. Prescribe positive integers $m_1=1$, $m_{k+1}-m_k\in\{0,1\}$,
integers $B_k\ge2$ and numbers $p_k>a$, $\eps_k>0$. Put
\[
 D_k=B_k+1,\qquad \kappa_j=\min\{k:m_k\ge j\}
\]
for the coordinates that occur. For each such $j$ prescribe a nonempty
open ball $\mathcal U_j\subset C(X,\R)$.

Coordinate $j$ starts at stage $\kappa_j$ with the partition
\[
 \cP_{\kappa_j-1,j}=\{(-\infty,0),[0,1),[1,\infty)\},
\]
whose middle interval is active. At stage $k$ let $R_j$ consist
of the left endpoints of the active cells of $\cP_{k-1,j}$ for
$j\le m_k$. Choose an input ball whose projection onto the old
coordinates lies in the preceding output ball and whose new
coordinate, if any, lies in $\mathcal U_j$. At stage one take an
input ball inside $\mathcal U_1$. Apply
Proposition~\ref{prop:joint-perturbation} to these partitions and
targets with $p=p_k$. Denote the output ball by $\mathcal B_k$ and
take its radius less than $2^{-k}$. We specify $\gamma$ and the
lower bound on the length $n$ in the proof below.

Only after obtaining $s$ do we split each active $[c,d)$. Choose
$h>0$ with $B_k h<\min\{s,d-c\}$. Take the $B_k$ intervals
\[
 [c+ih,c+(i+1)h)\qquad(i\in[B_k])
\]
as active children and the right remainder as inactive. Keep every
previously inactive cell unchanged. This gives $\cP_{k,j}$ with at
most $D_k$ children per cell and every active child within $s$ of
its parent's left endpoint.

Set $m_0=0$, $W_0(\ell)=1$ and $H_0=0$. Let $W_k(\ell)$ count the
distinct names in the partitions $(\cP_{k,j})_{j\le m_k}$ over all
$x\in X$ and all $f\in\overline{\mathcal B_k}$. This is the width-one
count of Lemma~\ref{lem:two-length-concatenation}(i). In particular,
\[
 H_k:=\lim_{\ell\to\infty}\frac{\log W_k(\ell)}{\ell}
     =\inf_{\ell\ge1}\frac{\log W_k(\ell)}{\ell}
\]
is determined at stage $k$.

\begin{proposition}\label{prop:joint-count}
The choices can be made so that for every $k\ge1$,
\begin{align}
 C_k&=4+m_k\log 7+m_k\log D_k,\qquad
 \Delta_k=m_k-m_{k-1},\label{eq:joint-cost}\\
 H_k&\le\max\{H_{k-1}+\Delta_k\log3,C_k\}
       +m_k\log2+p_k\log B_k+\eps_k.\label{eq:joint-recursion}
\end{align}
\end{proposition}

\begin{proof}
\emph{Step 1. Choosing the parameters.}
Fix $k$ and put $\zeta=\eps_k/3$. By
Lemma~\ref{lem:two-length-concatenation}(i), choose $K_\zeta\ge1$ with
$W_{k-1}(\ell)\le K_\zeta e^{(H_{k-1}+\zeta)\ell}$ for every $\ell$.
The new alphabet size is bounded by
\[
 A_k=D_k^{m_k}\prod_{j=1}^{m_k}|\cP_{k-1,j}|,
\]
using the initial partition for a new coordinate. Choose
$0<\gamma<1/4$ with $2\gamma\log A_k<\zeta$.
For large $n$ there are at most $2/\gamma$ designated intervals of
length $L=\lfloor\gamma n\rfloor$. Record their starts and references
and the start of the terminal interval. There are at most
$(n+2)^{c_\gamma}$ records. Take $n$ in Proposition~\ref{prop:joint-perturbation}
so large that
\[
 c_\gamma\log(n+2)+(1+2/\gamma)\log K_\zeta\le n\zeta.
\]
Only now use the resulting $s$ to choose the child widths.

\medskip
\noindent\emph{Step 2. Counting names on $G$.}
Fix the record. The set $G$ consists of at most $1+2/\gamma$ runs.
On a run of length $\ell$, projection of the closed output ball
into the previous ball gives at most $W_{k-1}(\ell)$ coarse names
on the old coordinates. The new coordinate, if present, contributes
at most $3^\ell$. Thus the total number of coarse names on $G$ is at most
\[
 K_\zeta^{1+2/\gamma}
 \exp\bigl(|G|(H_{k-1}+\Delta_k\log3+\zeta)\bigr).
\]
Every active child gives a hit in \eqref{eq:joint-hits}. There are
at most $p_kn$ such positions $(t,j)$ \emph{in total} over the
$m_k$ coordinates. For each coarse name,
Lemma~\ref{lem:two-length-concatenation}(iii) bounds the number
of refinements on $G$ by
\[
 \sum_{0\le i\le\min\{m_k|G|,p_kn\}}\binom{m_k|G|}{i}B_k^i
 \le 2^{m_kn}B_k^{p_kn}.
\]
The binary choices record the locations. Only the marked positions
require an active child index.

\medskip
\noindent\emph{Step 3. Counting names on the remaining intervals.}
Decode the designated intervals from left to right. At each start
the refined labels already specified determine the entire coarse
prefix. For the recorded reference, \eqref{eq:joint-names} therefore
bounds the number of coarse continuations on this interval by
$e^{(4+m_k\log7)L}$, uniformly over all realizations of the prefix.
One refinement contributes at most $D_k^{m_kL}$, giving at most
$e^{LC_k}$ choices. The terminal interval contributes at most
$A_k^{2L}\le e^{n\zeta}$.

\medskip
\noindent\emph{Step 4. Combining the estimates.}
If there are $d$ designated intervals, disjointness gives
\[
 |G|(H_{k-1}+\Delta_k\log3)+dLC_k
 \le n\max\{H_{k-1}+\Delta_k\log3,C_k\}.
\]
The record and run constants, the term $|G|\zeta$ and the terminal
interval together add at most $3n\zeta$ to the logarithm of the count.
Using $H_k\le n^{-1}\log W_k(n)$ proves \eqref{eq:joint-recursion}.
\end{proof}

\medskip
\noindent\emph{Continuous coordinates.}
The closed balls project into the preceding open balls and their
radii tend to zero. Their centers converge in each fixed coordinate
to functions $f_j\in\mathcal U_j$. For every $k$ the first $m_k$
limits belong jointly to $\overline{\mathcal B_k}$.
Set $P_0^*=1$. For coordinate $j$ apply Lemma~\ref{lem:compression}
to $(\cP_{k,j})_{k\ge\kappa_j-1}$ with $\kappa=\kappa_j$ and
$b_k=B_k$. Write $\phi_j$ for the resulting function and put
$v_j=\phi_j\circ f_j$. Since $\prod_{i=\kappa_j}^k B_i=P_k^*/P_{\kappa_j-1}^*$,
we have
\begin{equation}\label{eq:coordinate-oscillation}
 \sup_{s,t\in I}|\phi_j(s)-\phi_j(t)|
 \le\frac{P_{\kappa_j-1}^*}{P_k^*}
 \qquad(I\in\cP_{k,j},\ k\ge\kappa_j).
\end{equation}
The bound depends only on the branching numbers, even if the radius
$r$ used in the perturbation forces the active intervals to be very short.

\subsection{The common minimizing metric}
\begin{proof}[Proof of Theorem~\ref{thm:optimal}]
Choose a sequence $(g_j)_{j\ge1}$ dense in $C(X,[-1,2])$ and let
$\mathcal U_j$ be the ball of radius $1/4$ about $g_j$ in $C(X,\R)$.
Apply Proposition~\ref{prop:joint-count} to these balls with
\[
 m_k=\lfloor\sqrt k\rfloor,\qquad B_k=2^k,\qquad
 p_k=a+1/k,\qquad \eps_k=2^{-k}.
\]
For $x\ne y$ choose a continuous function into $[-1,2]$ taking the
values $-1$ and $2$ at $x$ and $y$, respectively. Some $g_j$ is
within $1/4$ of it. Since $f_j\in\mathcal U_j$, we get $f_j(x)<0$
and $f_j(y)>1$, so $v_j(x)=0$ and $v_j(y)=1$.

Define
\begin{equation}\label{eq:optimal-metric}
 d_*(x,y)=\sup_{j\ge1}\frac{|v_j(x)-v_j(y)|}{P_{\kappa_j-1}^*}.
\end{equation}
The tails tend uniformly to zero, so $d_*$ is continuous. The
coordinates separate points, making $d_*$ a metric, and compactness
makes it compatible with the topology of $X$. If two points have the
same level-$k$ name of length $l$, \eqref{eq:coordinate-oscillation}
bounds the contribution of the first $m_k$ coordinates to their Bowen
distance by $1/P_k^*$. For the remaining coordinates $\kappa_j>k$, so
their weights are at most $1/P_k^*$. Thus each name class has
$(d_*)_l$-diameter at most $1/P_k^*$. Taking open $(d_*)_l$-neighborhoods
of radius $1/(4P_k^*)$ gives a cover of mesh less than $\rho_k=2/P_k^*$.
Every such name of the limiting functions occurs in the union
counted by $W_k(l)$. Passing to the limit in $l$ gives
\begin{equation}\label{eq:optimal-scale}
 S_{d_*}(\rho_k)\le\lim_{l\to\infty}\frac{\log W_k(l)}l=H_k.
\end{equation}

Here $\kappa_j=j^2$ and $s_k=\log P_k^*=k(k+1)(\log2)/2$.
Iterating \eqref{eq:joint-recursion} from $H_0=0$ gives
\[
 H_k\le\max_{i\le k} C_i+
 \sum_{i=1}^k(\Delta_i\log3+m_i\log2+p_i\log B_i+\eps_i).
\]
Since $\sum_{i=1}^k\Delta_i=m_k$ and $D_i=2^i+1$, we have
\[
 \max_{i\le k}C_i+\sum_{i=1}^k m_i\log2=O(k^{3/2}),\qquad
 \sum_{i=1}^k p_i\log B_i=a s_k+k\log2.
\]
Thus $H_k\le a s_k+O(k^{3/2})$.
For every sufficiently small $\rho>0$, choose $k$ with
$\rho_k\le\rho<\rho_{k-1}$. By monotonicity and \eqref{eq:optimal-scale},
\[
 \frac{S_{d_*}(\rho)}{\log(1/\rho)}
 \le\frac{S_{d_*}(\rho_k)}{\log(1/\rho_{k-1})}
 \le\frac{a s_k+O(k^{3/2})}{s_{k-1}-\log 2}.
\]
Since $s_k/s_{k-1}\to1$ and $k^{3/2}/s_{k-1}\to0$, taking the upper
limit over all $\rho\to0$ yields
\[
 a\le\mathrm{mdim}_{\mathrm{M}}(X,T)\le\lowmd(X,T,d_*)\le\upmd(X,T,d_*)\le a.
\]
Thus $a=\mathrm{mdim}_{\mathrm{M}}(X,T)$ and $d_*$ realizes both minima.
\end{proof}

\subsection*{Acknowledgments}
R.S. was supported by the NSFC Nos.~12571198 and 12231013.

\end{document}